\documentclass[a4paper]{elsarticle}

\usepackage[utf8]{inputenc}
\usepackage{import}

\usepackage{fontawesome}
\usepackage{lipsum}

\usepackage[english]{babel}

\usepackage[margin=2.45cm]{geometry}

\usepackage{xcolor}

\usepackage{graphicx}
\usepackage{svg}
\usepackage{epstopdf}
\usepackage{tikz}
\usetikzlibrary{calc}
\usepackage{pgfplots}
\pgfplotsset{compat=newest}
\usepackage[percent]{overpic}
\usepackage{placeins}

\usepackage{circledsteps}
\pgfkeys{/csteps/fill color=white}
\pgfkeys{/csteps/inner ysep=5pt}
\pgfkeys{/csteps/inner xsep=5pt}

\usepackage{enumitem}
\setlist[1]{itemsep=-5pt}

\usepackage{amsmath}
\usepackage{amssymb,amsthm}
\usepackage{cases}
\usepackage{mathrsfs}
\usepackage{euscript}
\usepackage{bm}
\usepackage{stmaryrd}
\usepackage{mathtools}
\usepackage{empheq}

\theoremstyle{definition}
\newtheorem{example}{Example}

\usepackage{algorithm}
\usepackage{algpseudocode}

\usepackage{appendix}

\usepackage{pdflscape}
\usepackage{setspace}
\usepackage{framed}
\usepackage{pdfpages}

\usepackage{tabularx}
\usepackage{booktabs}

\usepackage{multicol}
\usepackage{multirow}
\usepackage{xparse}
\usepackage{xspace}
\usepackage{makecell}
\usepackage{tablefootnote}

\usepackage{footnote}

\usepackage{caption}
\usepackage{subcaption}

\usepackage[notref,notcite,final]{showkeys}

\usepackage[noprefix]{nomencl}
\makenomenclature

\renewcommand*\nompreamble{\begin{multicols}{2}}
\renewcommand*\nompostamble{\end{multicols}}

\usepackage{etoolbox}
\usepackage{stackengine}
\setstackgap{S}{1.75pt}
\usepackage{comment}

\biboptions{sort&compress}
\usepackage[numbers]{natbib}
\usepackage[colorlinks=true]{hyperref}
\usepackage{cleveref}

\def \usetodonotes{} 

\ifdefined\usetodonotes

\definecolor{C0}{HTML}{1F77B4}
\definecolor{C1}{HTML}{FF7F0E}
\definecolor{C2}{HTML}{2ca02c}
\definecolor{C3}{HTML}{d62728}
\definecolor{C4}{HTML}{9467bd}
\definecolor{C5}{HTML}{8c564b}

\usepackage[textsize=scriptsize]{todonotes}

\NewDocumentCommand{\JU}{O{} m}{%
    \todo[fancyline,color=C0!10,linecolor=C0,bordercolor=C0,#1]{JU: #2}%
}
\NewDocumentCommand{\PR}{O{} m}{%
    \todo[fancyline,color=C1!10,linecolor=C1,bordercolor=C1,#1]{PR: #2}%
}

\newlength{\todostripwidth}
\usepackage{atbegshi}
\AtBeginShipout{%
    \AtBeginShipoutUpperLeft{%
        \begin{tikzpicture}[overlay,remember picture]
            \fill [gray!0] (current page.north east) rectangle
                ($ (current page.south east) - (\todostripwidth,0cm) $);
        \end{tikzpicture}
    }
}

\else

\NewDocumentCommand{\JU}{O{} m}{}
\NewDocumentCommand{\PR}{O{} m}{}

\fi

\newcommand{\md}{\kern0.1em---\kern0.1em\ignorespaces}
\newcommand{\nd}{\kern0.1em--\kern0.1em\ignorespaces}

\makeatletter
\newcommand{\multiline}[1]{%
  \begin{tabularx}{\dimexpr\linewidth-\ALG@thistlm}[t]{@{}X@{}}
    #1
  \end{tabularx}
}
\makeatother

\definecolor{editblue}{RGB}{15,75,190}
\newif\ifshowedits
\showeditstrue

\definecolor{myblue}{RGB}{0, 0, 204}

\allowdisplaybreaks
\makeatletter
\newcommand{\fullead}[2]{%
  \@eadauthor={#1}%
  \ead{#2}%
}
\makeatother
\begin{document}

\begin{frontmatter}

\author[add1]{J.~Ulloa\corref{cor1}\fnref{fn1}} 
\fullead{Jacinto Ulloa}{julloa@umich.edu}
\author[add1]{P.~Rodríguez\fnref{fn1}} 
\fullead{Patricio Rodríguez}{patrod@umich.edu}
\author[add2,add3]{E.~Samaniego} 
\fullead{Esteban Samaniego}{esteban.samaniego@ucuenca.edu.ec}
\author[add4]{M.P.~Ariza} 
\fullead{María del Pilar Ariza Moreno}{mpariza@us.es}
\author[add5,add6]{M.~Ortiz} 
\fullead{Michael Ortiz}{ortiz@aero.caltech.edu}

\cortext[cor1]{Corresponding author}
\fntext[fn1]{These authors contributed equally.}

\address[add1]{Department of Mechanical Engineering, University of Michigan, Ann Arbor, MI 48109, USA}
\address[add2]{Facultad de Ingeniería, Universidad de Cuenca, Cuenca 010150, Ecuador}
\address[add3]{Departamento de Recursos Hídricos y Ciencias Ambientales, Universidad de Cuenca, Cuenca 010150, Ecuador}
\address[add4]{Escuela Técnica Superior de Ingeniería, Universidad de Sevilla, 41092 Sevilla, Spain}
\address[add5]{Division of Engineering and Applied Science, California Institute of Technology, Pasadena, CA 91125, USA}
\address[add6]{Centre Internacional de Mètodes Numèrics en Enginyeria, Universitat Politècnica de Catalunya, 08034 Barcelona, Spain}

\title{Homogenization of disordered mechanical lattices}

\begin{abstract}
 We explore the effect of structural disorder on the effective response of mechanical metamaterials. Specifically, we examine a class of disordered lattices whose joints are perturbed while preserving the connectivity of a reference regular metamaterial. We periodically extend finite samples of the perturbed geometry and apply variational homogenization to each resulting lattice, obtaining realization-dependent generalized continuum models. For a two-dimensional example, the differences between sampled homogenized energies and fully aperiodic discrete responses decrease as the macrocell size increases over the range investigated, consistent with statistical self-averaging. We demonstrate the approach by comparison with discrete simulations, first through a body-force problem, for which the homogenized continuum is solved via finite elements, and then through a double-cantilever beam, for which the homogenized coefficients enable a semi-analytical prediction of disorder-induced changes in global compliance.
\end{abstract}


\end{frontmatter}
\tableofcontents

\section{Introduction}

The macroscopic constitutive behavior of mechanical metamaterials is governed not only by the properties of the constituent materials but also by the connectivity and geometry of the microstructure. Relatively simple rearrangements of bars and joints can therefore generate substantially different responses~\cite{Gibson1999,Ashby2006,Fleck2010,Bertoldi2017,Jiao2023}. Most mechanical metamaterials are designed as periodic lattices, with a well-defined unit-cell geometry. Periodic homogenization provides a natural tool for describing such structures under a separation of scales, enabling predictive modeling at scales much larger than the characteristic microstructural length. In practice, however, geometrical disorder may be introduced either incidentally by manufacturing variability or deliberately by design~\cite{romijn2007fracture, Fulco2025, Choukir2025, mukhopadhyay2017stochastic, zaiser2023disordered}. As a consequence, periodicity is generally lost, entailing a fundamental challenge for conventional periodic homogenization.

The continuum limit of periodic lattices can be determined from the behavior of a finite unit cell. For regular architectures, structural analysis provides analytical estimates of the effective stiffness and strength, including their scaling with relative density~\cite{Gibson1999,Deshpande2001octet,Ashby2006}, with the corresponding exponents depending on whether the response is dominated by stretching or bending of the bars~\cite{Deshpande2001}. Effective properties of general periodic lattices are also commonly obtained using computational methods~\cite{Vigliotti2012,Phlipot2019,Danesh2023}, including recent data-driven techniques~\cite{Weinberg2023,Zhang2024,Zhou2026}. Moreover, variational discrete-to-continuum methods have been used to identify the limiting energy directly and establish the convergence of the energies and minimizing solutions~\cite{Braides2004}. In frame lattices, bending and torsion of the bars, together with the rotational degrees of freedom of the joints, lead to a non-standard continuum limit. In particular, variational homogenization in the geometrically linear setting~\cite{Ariza2024} shows that the zeroth-order limit is a local but micropolar continuum~\cite{Eringen1966}. The convergence of the discrete response towards this limit has been assessed numerically for several boundary-value problems in two- and three-dimensional periodic metastructures~\cite{Ulloa2025}. Furthermore, higher-order homogenization has been employed to retain size effects in the continuum model~\cite{Ulloa2024}. 

In contrast, disordered lattices exhibit unusual scaling laws, for which closed-form expressions are generally unavailable~\cite{RayneauKirkhope2019,zaiser2023disordered}. For disordered media lacking a periodic unit cell, stochastic homogenization can be employed to identify deterministic effective properties under suitable stationarity and ergodicity assumptions~\cite{DalMaso1986,Alicandro2011,Milton2002,Torquato2002}. Computational estimates are commonly obtained from finite samples, with accuracy depending on sample size and the number of sampled realizations~\cite{Kanit2003}. A common approximation consists of periodically extending a finite representative volume (RVE) and computing its effective properties from periodic homogenization. Convergence of this construction with increasing RVE size has been established for random continuum media and discrete systems~\cite{Bourgeat2004,gloria2015quantification,Haberland2024}. For a finite RVE, the resulting error comprises a systematic component, corresponding to bias from artificial long-range correlations induced by periodization, and a random component, corresponding to variability among realizations~\cite{gloria2015quantification}.

In the present work, we consider mechanical lattices whose joint locations are randomly perturbed from those of a reference periodic structure. We address the resulting loss of periodicity by retaining a periodic representation at the level of finite RVEs while progressively increasing their size. Perturbations are sampled within a macrocell spanning $h$ elementary unit cells along each Bravais direction and periodically extended. At fixed $h$, each mechanically stable realization admits the periodic variational homogenization considered below. The resulting energy density has a micropolar form and permits coupling between macroscopic strain and relative rotation when the periodized RVE lacks centrosymmetry. As the macrocell becomes larger, it includes an increasing number of statistically independent perturbations and provides an increasingly representative sample. We numerically assess the convergence of the resulting sequence towards the response of discrete aperiodic metastructures.

The main contributions concern the treatment of geometrical disorder within the variational homogenization of frame lattices. First, we formulate geometrical disorder at the discrete level by randomly perturbing the joint locations while preserving the lattice connectivity, and construct periodized approximations using finite RVEs of increasing size. We then identify the corresponding realization-dependent generalized continuum energy and show that the loss of centrosymmetry of the periodized RVE introduces coupling between the macroscopic strain and relative rotation. For the one-cell RVE, we further obtain closed-form estimates of the effective coefficients in the small-perturbation regime. Finally, numerical comparisons show decreasing discrepancies from fully aperiodic discrete responses and decreasing realization variability as the macrocell size increases over the investigated range.

The paper is organized as follows. Section~\ref{sec:discrete} introduces the discrete lattice geometry, including the random joint perturbations and their periodization. Section~\ref{sec:contlim} derives the generalized continuum limit. Section~\ref{sec:effective} specializes the framework to a perturbed $45^\circ$-square lattice. Section~\ref{sec:verification} presents numerical comparisons between the homogenized models and fully aperiodic discrete simulations for a body-force problem and a double-cantilever beam specimen. The final section provides conclusions and~perspectives.

\section{Discrete metastructures with disorder}\label{sec:discrete}

\subsection{Regular metamaterials}

Periodic lattices in $\mathbb{R}^n$, where $n$ is the spatial dimension, are typically characterized by bars and joints partitioned into distinct \emph{classes}~\cite{Ariza2024}. Each joint class spans a shifted Bravais lattice with joint positions
\begin{equation}
x(l,\alpha) = b(\alpha) + \sum_{i=1}^{n} l^i a_i, \quad l\in\mathbb{Z}^n,
\label{eq:shifted_Bravais_lattice}
\end{equation}
where $b(\alpha) \in \mathbb{R}^n$ is a shift vector for joint class $\alpha$, $(l^i)_{i=1}^n$ is an array of integer lattice coordinates, and $(a_i)_{i=1}^n$ are basis vectors of $\mathbb{R}^n$. Bar classes, on the other hand, are defined by the classes of their adjacent joints and their orientation. The geometry of a metastructure built from a given metamaterial occupying a region $\Omega\subseteq \mathbb{R}^n$ can thus be described by a pair of index sets denoted by $I$ and $J$ for joints and bars, respectively~\cite{Ariza2024}. These sets include only joints and bars fully contained in $\Omega$,
\begin{align}
I &= \{(l,\alpha)\in \mathbb{Z}^n \times \{1, \dots, N\} \ : \ \text{joint $(l,\alpha)$ in }\Omega\}, \label{eq:referenceI}\\
J &= \{(m,\beta)\in \mathbb{Z}^n \times \{1, \dots, M\} \ : \ \text{bar $(m,\beta)$ in }\Omega\},
\label{eq:referenceJ}
\end{align}
where $N$ and $M$ denote the number of joint and bar classes indexed by $\alpha$ and $\beta$, respectively. The joint coordinates of bar $(m, \beta)$ are given by
\begin{equation}
    x(m^{\pm}, \beta^{\pm}) = b(\beta^{\pm}) + \sum_{i=1}^{n} {m^i}^{\pm} a_i,
    \label{eq:xbar_ref}
\end{equation}
where we denote the initial $(-)$ and end $(+)$ joints as $(m^{\pm}, \beta^{\pm})$. The corresponding vector between joints reads
\begin{equation}
    \Delta x(\beta) = x(m^+, \beta^+) - x(m^-, \beta^-).
    \label{eq:dx_ref}
\end{equation}

The energy of linear elastic metastructures formed by Euler--Bernoulli bars depends on the nodal displacements $v(l, \alpha) \in \mathbb{R}^n$ and linearized rotations $\theta(l, \alpha) \in \mathbb{R}^{n(n-1)/2}$, representing the degrees of freedom associated with joint $(l,\alpha)$ and collected in a generalized displacement vector
\begin{equation} \label{FFPJsh}
    u(l,\alpha) = (v(l,\alpha); \theta(l,\alpha)).
\end{equation}
At the bar level, we denote the vector of degrees of freedom of the joints connected to a bar $(m,\beta)$ by 
$$
    U_{\mathrm{bar}}(m,\beta) = \left( u^-(m,\beta) ; u^+(m,\beta) \right).
$$

From elementary beam theory~\cite{TimoshenkoYoung1965}, the energy of a single bar, referred to its local axes, is given by 
\begin{equation}
    \begin{aligned}
    E_\mathrm{ref}(U_\mathrm{ref}) = \frac{EA}{2L} (v_1^+-v_1^-)^2 + \frac{GI_1}{2L} (\theta_1^+-\theta_1^-)^2 +
        \frac{EI_{2}}{2L} (\theta_2^+-\theta_2^-)^2 + \frac{EI_{3}}{2L} (\theta_3^+ - \theta_3^-)^2 \\
        +\frac{6EI_{2}}{L} \left(\frac{v_3^+ - v_3^-}{L} + \frac{\theta_2^+ + \theta_2^-}{2}\right)^2 +
        \frac{6EI_{3}}{L} \left(\frac{v_2^+ - v_2^-}{L} - \frac{\theta_3^+ + \theta_3^-}{2}\right)^2,
    \end{aligned}
\end{equation}
where $U_{\mathrm{ref}}=\mathrm RU_\mathrm{bar}$ is the vector of degrees of freedom in the local coordinate system, where $\mathrm R$ is the corresponding rotation matrix from the global frame of reference, $L$ is the length of the bar, $A$ is the cross-sectional area, $G$ is the shear modulus, $E$ is the Young's modulus, $I_1$ is the torsional moment of inertia about the longitudinal axis $x_1$, and $I_2$ and $I_3$ are the second moments of area about the principal axes $x_2$ and $x_3$. For planar two-dimensional materials deforming in the $(x_1,x_2)$-plane, the energy of a single bar takes the reduced form
\begin{equation}
    E_\mathrm{ref}(U_\mathrm{ref}) = \frac{EA}{2L} (v_1^+-v_1^-)^2   + \frac{EI_{3}}{2L} (\theta_3^+ - \theta_3^-)^2 +
        \frac{6EI_{3}}{L} \left(\frac{v_2^+ - v_2^-}{L} - \frac{\theta_3^+ + \theta_3^-}{2}\right)^2.
        \label{eq:refenergy}
\end{equation}

Summing the elastic energy of every bar in $J$, the total elastic energy of the metastructure follows as
\begin{equation}
    E(u) = \sum_{(m, \beta) \in J} E_\mathrm{ref}(\mathrm R(m, \beta)\,U_{\mathrm{bar}}(m, \beta)),
    \label{eq:refEenergy}
\end{equation}
where $\mathrm R(m, \beta)$ transforms the global degrees of freedom of bar $(m, \beta)$ to the local coordinate system. Suppose, further, that the metamaterial is subject to macroscopic loads 
\begin{equation}
    f_0(x) = (q_0(x);m_0(x)),
\end{equation}
where $q_0(x)$ and $m_0(x)$ are distributed forces and moments, respectively, which are continuous fields that localize to the joints when performing work on the metastructure. The localization of external forces to each joint class $\alpha$ depends on
its relative joint density $\rho_\alpha$. The total potential energy is then given by
\begin{equation}
    F(u)  = E(u) - \sum_{(l,\alpha) \in I} \rho_{\alpha}V f_0(x(l,\alpha))\cdot  u(x(l,\alpha)), \qquad \sum_{\alpha=1
}^N \rho_\alpha = 1,
    \label{eq:Fref}
\end{equation}
where $V$ is the volume of the unit cell of the spanning Bravais lattice. Since all joint classes are spanned by shifted copies of the same Bravais lattice, they have equal density and $\rho_\alpha=1/N$.

\subsection{Nodal perturbations}

Taking the formulation above as a point of departure, we define a family of disordered metamaterials with random perturbations applied to the joint positions. For the sake of generality, we assign to each joint class $\alpha \in \{1, \dots, N\}$ a possibly different probability distribution $P_\alpha$, which characterizes random perturbation vectors $\delta(l,\alpha)\in\mathbb{R}^n$ added to~\eqref{eq:shifted_Bravais_lattice}. A disordered metamaterial is thus generated, with joint coordinates
\begin{equation}
    x(l,\alpha) = b(\alpha) + \sum_{i=1}^{n} l^i a_i + \delta(l,\alpha).
    \label{eq:perturbed_Bravais_lattice}
\end{equation}
We restrict attention to perturbations that preserve the reference connectivity and keep all members non-degenerate. The mapping between reference and perturbed joints and bars is therefore one-to-one, and the connectivity index sets in~\eqref{eq:referenceI} and~\eqref{eq:referenceJ} are retained. A bounded perturbation distribution can enforce geometric admissibility; the Gaussian distributions used later are unbounded, so this requirement must be checked for the realizations sampled in practice.

The joint coordinates of a bar $(m, \beta)$ now take the perturbed form
\begin{equation}
    x(m^{\pm}, \beta^{\pm}) = b(\beta^{\pm}) + \sum_{i=1}^{n} {m^i}^{\pm} a_i + \delta(m^\pm,\beta^{\pm}),
\end{equation}
while the corresponding vector between joint coordinates reads
\begin{equation}
    \Delta x(m, \beta) = x(m^+, \beta^+) - x(m^-, \beta^-).
\end{equation}
In contrast with the reference counterpart~\eqref{eq:dx_ref} for the regular metamaterial, $\Delta x$ may now depend on the lattice coordinate $m$, so that bars originating from the same reference class $\beta$ may have different lengths.

The potential energy of the perturbed metastructure is given by
\begin{equation}
    \begin{aligned}
    F^\delta(u) = 
      E^\delta(u)
    - \sum_{(l,\alpha) \in I} \rho_{\alpha}V f_0(x(l,\alpha))\cdot  u(x(l,\alpha)), \qquad \sum_{\alpha=1
}^N \rho_\alpha = 1.
    \label{eq:disc_pert_energy}
    \end{aligned}
\end{equation}
Hereinafter, a superscript $\delta$ denotes a quantity corresponding to a realization of the perturbed~geometry.

\subsection{Periodization}\label{sec:fourier}

\begin{figure}[b!]
\centering
\includegraphics[trim={0 0cm 0 0cm},clip, width=0.9\hsize]{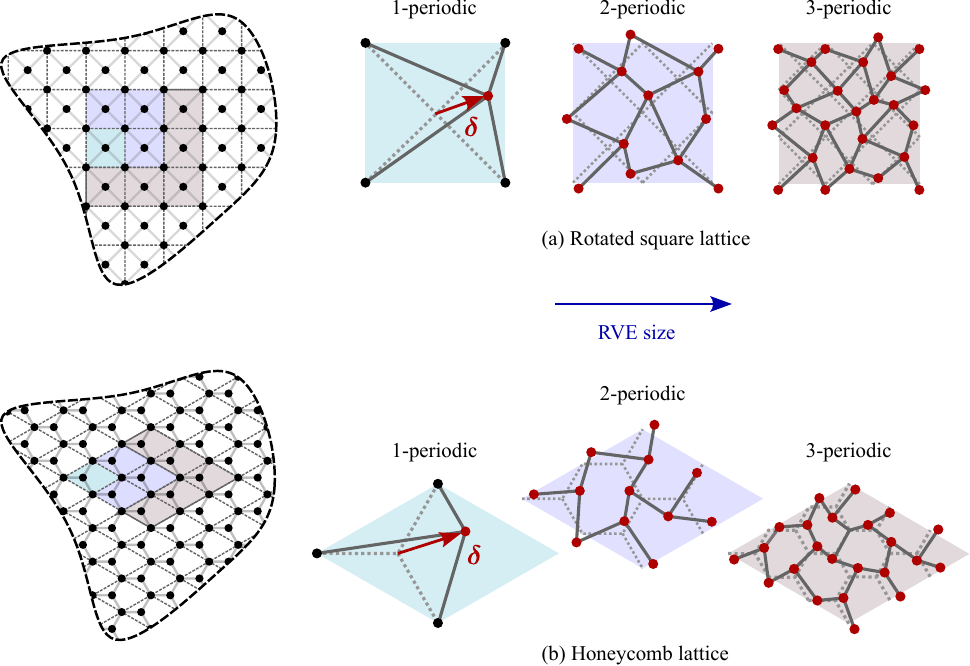}
\caption{\small Periodization of disordered metamaterials with $h=1,2,3$.}
\label{fig-2d_semidisordered}
\end{figure}

In the metamaterials described above, periodicity is only statistical, i.e., joints belonging to the same class follow the same probability distribution, while their sampled perturbations may differ. To facilitate the mathematical treatment, we sample the perturbations within a finite cell and periodically repeat the resulting realization throughout the metamaterial, thereby enabling homogenization in Fourier space (section~\ref{sec:contlim}). Of course, the resulting periodized metastructures differ from fully aperiodic lattices that lack translational symmetry. To address this, we consider increasingly large periodic cells spanning $h$ reference unit cells along each Bravais direction, and refer to the resulting metastructure as $h$-periodic (Figure~\ref{fig-2d_semidisordered}). These cells serve as periodic \emph{macrocells}, or \emph{representative volume elements} (RVEs), which become geometrically more complex and statistically richer as $h$ increases. Under stationarity, ergodicity, and suitable mechanical stability assumptions, the effective response is expected to approach that of the infinite aperiodic system as $h\to\infty$~\cite{gloria2015quantification}. This paper assesses that approximation numerically rather than proving its convergence for frame networks.

Building on this premise, we consider an infinite metastructure, such that $\Omega=\mathbb{R}^n$, and describe an $h$-periodic realization using the Bravais basis $(h a_i)_{i=1}^n$. With respect to this basis, a macrocell contains
\begin{equation}
    N_h=h^nN
\end{equation}
joint classes, which we index by $\nu\in\{1,\ldots,N_h\}$. Each macrocell class $\nu$ originates from a joint class $\alpha(\nu)\in\{1,\ldots,N\}$ of the reference lattice and inherits its perturbation distribution $P_{\alpha(\nu)}$. 

\begin{figure}[t!]
    \centering
    \includegraphics[width=0.99\textwidth]{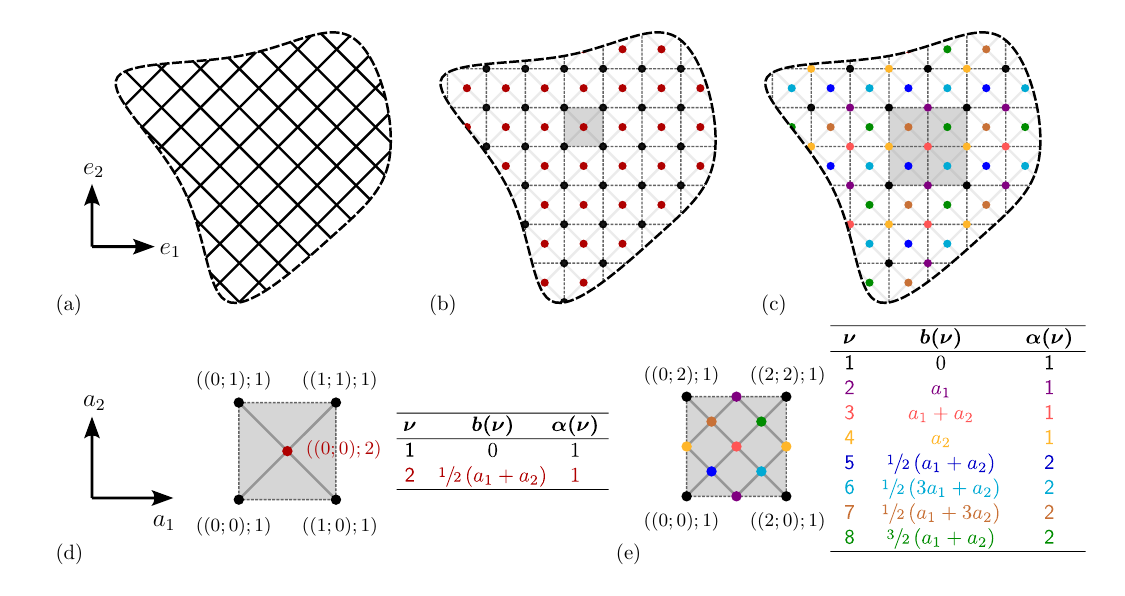}
    \caption{(a) Rotated square lattice with joint positions spanning (b,d) a two-class $1$-periodic unit cell and (c,e) an eight-class $2$-periodic macrocell. Each macrocell class inherits the perturbation distribution of its corresponding primitive joint~class.}
    \label{fig:semi_disordered_examples_square}
\end{figure}

\begin{figure}[t!]
    \centering
    \includegraphics[width=0.99\textwidth]{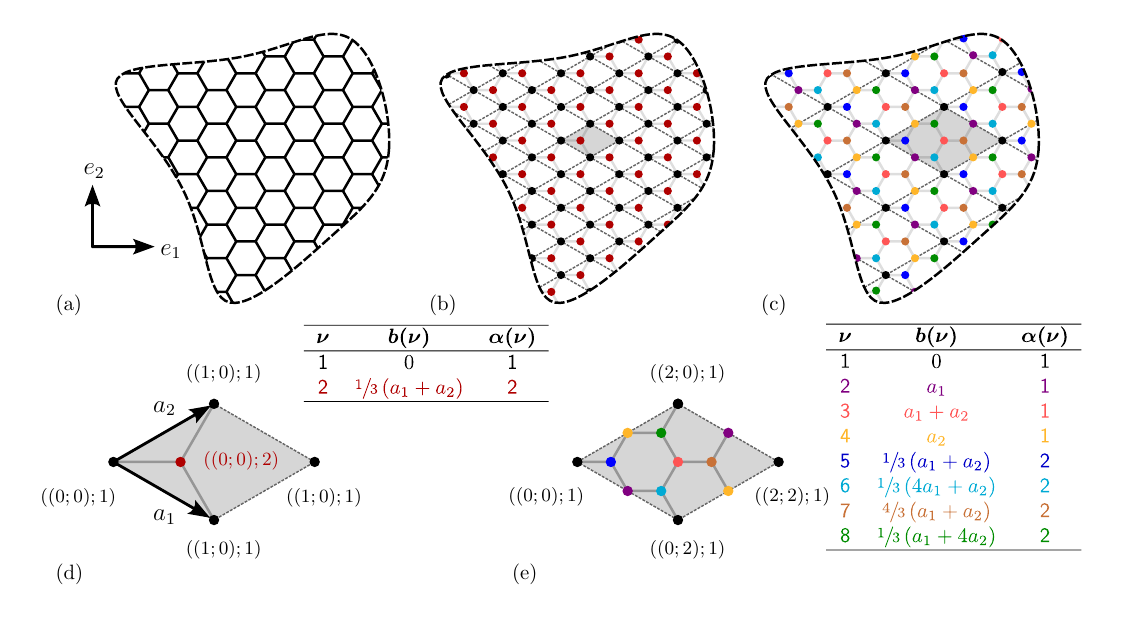}
    \caption{(a) Honeycomb lattice with joint positions spanning (b,d) a two-class $1$-periodic unit cell and (c,e) an eight-class $2$-periodic macrocell. Each macrocell class inherits the perturbation distribution of its corresponding primitive joint class.}
    \label{fig:semi_disordered_examples_hexa}
\end{figure}

Let $b(\nu)$ denote the reference position of joint class $\nu$ within the macrocell, chosen modulo translations by the superlattice generated by $(h a_i)_{i=1}^n$. Thus, joints on opposite macrocell boundaries, related by a translation $h a_i$, belong to the same macrocell class and share the same realized perturbation. For a given $h$-periodic realization $\delta$, we sample independent perturbations
\begin{equation}
    \delta(\nu)\sim P_{\alpha(\nu)},
    \qquad
    \nu=1,\ldots,N_h.
    \label{eq:macrocell_perturbations}
\end{equation}
The resulting realization is a periodic lattice with joint positions
\begin{equation}
    x(l,\nu)
    =
    b(\nu)
    +
    \sum_{i=1}^{n} h\,l^i a_i
    +
    \delta(\nu),
    \qquad
    l\in\mathbb{Z}^n,
    \quad
    \nu=1,\ldots,N_h,
    \quad
    h\in\mathbb{Z}_+.
    \label{eq:periodized_joint_classes}
\end{equation}
Figures~\ref{fig:semi_disordered_examples_square} and~\ref{fig:semi_disordered_examples_hexa} illustrate the macrocell descriptions for the rotated square and honeycomb lattices, respectively, with $h=1$ and $h=2$.


\subsection{Fourier transform analysis}

Following \citet{Ariza2024}, we collect the Fourier amplitudes associated with the $N_h$ joint classes into the vector
\begin{equation}
    \hat{u}(k)
    =
    \big(
    \hat{u}(k,1);
    \ldots;
    \hat{u}(k,N_h)
    \big),
    \label{eq:fourier_joint_array}
\end{equation}
not renamed for notational simplicity. The displacement field of each joint class admits the discrete Fourier representation
\begin{equation}
    u(x(l,\nu))
    =
    \frac{1}{(2\pi)^n}
    \int_B
    \exp\!\big(i k\cdot x(l,\nu)\big)
    \hat{u}(k,\nu)\,
    \mathrm{d}k,
    \qquad
    \nu=1,\ldots,N_h,
    \label{eq:fourier_displacements}
\end{equation}
where $k$ is the wave vector and $B$ is the first Brillouin zone associated with the Bravais basis $(h a_i)_{i=1}^n$. Applying Parseval's theorem to the elastic energy gives
\begin{equation}
    E^{\delta,h}(u)
    =
    \frac{1}{(2\pi)^n}
    \int_B
    \frac{1}{2}
    \mathrm{D}^{\delta,h}(k)\,\hat{u}(k)
    \cdot
    \hat{u}^*(k)\,
    \mathrm{d}k,
    \label{eq:perturbed_energy_fourier}
\end{equation}
where $\mathrm{D}^{\delta,h}(k)$ is the dynamical matrix associated with the $h$-periodic realization $\delta$. Note that all quantities associated with the dynamical matrix and the energy depend on both the realization $\delta$ and the periodization parameter $h$. For simplicity, we omit these dependencies from the notation when no ambiguity~arises.

The macroscopic loading is localized to the $N_h$ joint classes through the matrix $\mathrm{L}$, such that
\begin{equation}
    \hat{f}(k)
    =
    \mathrm{L}\hat{f}_0(k),
    \qquad
    \mathrm{L}
    =
    \begin{pmatrix}
        \rho_1\\
        \vdots\\
        \rho_{N_h}
    \end{pmatrix}
    \otimes \mathrm{I},
    \qquad
    \sum_{\nu=1}^{N_h}\rho_\nu=1,
    \label{eq:localization_matrix}
\end{equation}
where $\mathrm{I}$ is the identity matrix of dimension $n(n+1)/2$, corresponding to the degrees of freedom of a joint. For equal class densities, $\rho_\nu=1/N_h$. The macroscopic load has the Fourier representation
\begin{equation}
    f_0(x)
    =
    \frac{1}{(2\pi)^n}
    \int_{\mathbb{R}^n}
    \exp(i k\cdot x)\,
    \hat{f}_0(k)\,
    \mathrm{d}k.
    \label{eq:fourier_macroscopic_load}
\end{equation}
Combining the Fourier representation of the elastic energy~\eqref{eq:perturbed_energy_fourier} with the Fourier representation of the macroscopic load~\eqref{eq:fourier_macroscopic_load} and its localization to the joint classes~\eqref{eq:localization_matrix}, the total potential energy~\eqref{eq:disc_pert_energy} takes the form
\begin{equation}
    F^{\delta,h}(u)
    =
    \frac{1}{(2\pi)^n}
    \int_B
        \frac{1}{2}
        \mathrm{D}^{\delta,h}(k)\,\hat{u}(k)
        \cdot
        \hat{u}^*(k)
    \,\mathrm{d}k
    -
    \frac{1}{(2\pi)^n}
    \int_B
        \mathrm{L}\hat{f}_0(k)
        \cdot
        \hat{u}^*(k)
    \,\mathrm{d}k.
    \label{eq:total_energy_in_fourier_form}
\end{equation}

\subsection{Scaling}\label{sec:scaling}

We consider a sequence of increasingly fine metastructures scaled by a small parameter $\epsilon>0$ and study the asymptotic behavior of the corresponding potential energies $\left(F_\epsilon^{\delta,h}\right)$ as $\epsilon\to0$ at fixed periodicity $h$ and realization $\delta$. Note that $h$ controls the disorder represented within the periodic macrocell, whereas $\epsilon$ controls the scale separation between the discrete and continuum scales.

Let us denote the microscopic (discrete) scale with the coordinates $x_\epsilon$ and the macroscopic (continuum) scale with the coordinates $x$. We consider the scaling rules~\cite{Ariza2024}
\begin{equation}
    x_\epsilon = x/\epsilon,
    \qquad
    v_\epsilon(x) = \epsilon v(x_\epsilon),
    \qquad
    \theta_\epsilon(x) = \theta(x_\epsilon),
    \label{eq:xscrules}
\end{equation}
and write the sequence of scaled elastic energies as
\begin{equation}
    E_\epsilon^{\delta,h}(u_\epsilon;\Omega)
    =
    \epsilon^n E^{\delta,h}(u;\Omega/\epsilon),
    \label{eq:scaledF}
\end{equation}
where the factor $\epsilon^n$ converts microscopic energy to macroscopic energy density; the existence of a nontrivial limit also requires the bar-stiffness scaling and stability assumptions of the periodic frame model~\cite{Ariza2024}. From~\eqref{eq:total_energy_in_fourier_form}, the scaled potential energy reads
\begin{equation}
    F_\epsilon^{\delta,h}(u_\epsilon)
    =
    \frac{1}{(2\pi)^n}
    \int_{B/\epsilon}
        \frac{1}{2}
        \mathrm{D}_\epsilon^{\delta,h}(k)\,\hat{u}_\epsilon(k)
        \cdot
        \hat{u}_\epsilon^*(k)\,
    \mathrm{d}k - \frac{1}{(2\pi)^n}
    \int_{B/\epsilon} \mathrm{L}\hat{f}_0(k)
        \cdot
        \hat{u}_\epsilon^*(k)\,
    \mathrm{d}k,
    \label{eq:F_scaled_perturbed}
\end{equation}
where $B/\epsilon$ is the Brillouin zone of the scaled metastructure. The scaled dynamical matrix is given by
\begin{equation}
    \mathrm{D}_\epsilon^{\delta,h}(k)
    =
    \mathrm{S}_\epsilon
    \mathrm{D}^{\delta,h}(k_\epsilon)
    \mathrm{S}_\epsilon,
    \qquad
    k_\epsilon=\epsilon k,
    \quad
    \mathrm{S}_\epsilon
    =
    \mathrm{I}_{N_h}
    \otimes
    \mathrm{diag}\bigg( \underbrace{\frac{1}{\epsilon}, \dots, \frac{1}{\epsilon}}_{n \text{ times}}, 
\underbrace{\vphantom{\frac{1}{\epsilon}} 1, \dots, 1}_{{n(n-1)}/{2} \text{ times}}
    \hspace{-1em}  \bigg),
    \label{eq:scaled_dynamical_matrix}
\end{equation}
where the scaling matrix $\mathrm{S}_\epsilon$ accounts for the rules~\eqref{eq:xscrules} for all $N_h$ joint classes.

For fixed $h$ and $\delta$, we assume mechanical stability (no unintended zero-energy mechanisms) and coercivity after rigid-body motions are removed. The dynamical matrix is then invertible on the constrained space, or for the nonzero wave vectors entering the following calculation. Rigid translations produce the usual zero mode at $k=0$, so an unrestricted inverse at that wave vector is not intended. The minimizing generalized displacements are consequently obtained, on the stable subspace, as
\begin{equation}
    \hat{u}_\epsilon^{\delta,h}(k)
    =
    {\mathrm{D}_\epsilon^{\delta,h}(k)}^{-1}
    \mathrm{L}\hat{f}_0(k),
    \qquad
    k\in B/\epsilon.
    \label{eq:minimizers}
\end{equation}
Substitution in~\eqref{eq:F_scaled_perturbed} yields the corresponding minimum potential energy
\begin{equation}
    \begin{aligned}
    m\big(E_\epsilon^{\delta,h};f_0\big)
    \coloneqq
    \min F_\epsilon^{\delta,h}(u_\epsilon)
    &=
    F_\epsilon^{\delta,h}(u_\epsilon^{\delta,h})
    \\
    &=
    -
    \frac{1}{(2\pi)^n}
    \int_{B/\epsilon}
    \frac{1}{2}
    \left(        \mathrm{L}^{\mathsf T}
        {\mathrm{D}_\epsilon^{\delta,h}(k)}^{-1}
        \mathrm{L} \right) \hat{f}_0(k)
    \cdot
    \hat{f}_0^*(k)
    \,\mathrm{d}k.
    \end{aligned}
    \label{eq:meps}
\end{equation}
This sequence provides the point of departure for the homogenization analysis in section~\ref{sec:contlim}.

\section{Homogenization}\label{sec:contlim}

This section presents the variational homogenization of the $h$-periodic realizations, including the continuum limit, the form of the effective energy density, and the statistical approximation of the fully aperiodic response.

\subsection{Continuum limit}

For fixed $h$ and $\delta$, we use the periodic-frame continuum limit of~\citet{Ariza2024}, understood variationally as $\Gamma$-convergence~\cite{Dalmaso1993}. In brief, $\Gamma$-convergence supplies a lower bound for the energy of every converging sequence and a matching recovery sequence for each continuum field. Together with equicoercivity, compatible loading, and removal of rigid modes, these properties yield convergence of minimum energies and, up to subsequences, minimizers. Thus, under the stability assumptions of the periodic model and for admissible $\epsilon$-independent loads,
\begin{equation}
     m\big(E^{\delta,h}_{0};f_0\big) = \lim_{\epsilon\to 0} m\big(E_{\epsilon}^{\delta,h};f_0\,\big) =  -
    \frac{1}{(2\pi)^n}
    \int_{\mathbb{R}^n}
        \frac{1}{2}
        {\mathrm{D}}^{\delta,h}_{0}(k)^{-1} \hat{f}_0(k) \cdot \hat{f}_0^*(k)
    \, \mathrm{d}k \eqqcolon  - E^{\delta,h\,*}_{0}(f_0),
    \label{eq:lim}
\end{equation}
where $E^{\delta,h\,*}_{0}(f_0)$ is a \emph{dual} effective energy functional. Its Legendre transform, in the sense of convex analysis~\cite{Rockafellar1970}, yields the variational limit as a function of the macroscopic displacements and rotations, i.e., the continuum energy functional $E_0^{\delta,h}(u_0)$ in \emph{primal} form.

The limit is greatly simplified in the case of linear metastructures, where the total energy takes a quadratic form (see, e.g., \citet{Dalmaso1993} for background on $\Gamma$- and $G$-convergence of quadratic forms). For the stable long-wavelength modes ($k\neq0$), the effective dynamical matrix is characterized by
\begin{equation}
    \mathrm{D}_0^{\delta,h}(k)^{-1} = \lim_{\epsilon \to 0}\mathrm{L}^\mathsf{T}\,\mathrm{D}_\epsilon^{\delta,h}(k)^{-1}\,\mathrm{L}.
    \label{eq:D0d}
\end{equation}
A Legendre transform of the dual energy~\eqref{eq:lim} followed by an inverse Fourier transform then gives the continuum energy functional (cf.~\citet{Ariza2024})
\begin{equation} \label{eq:E0_sigma}
    E^{\delta,h}_{0}(v_0,\theta_0)
    =
    \int_{\mathbb{R}^n}
        W^{\delta,h}_{0}(\varepsilon_0(x),\gamma_0(x))
    \, \mathrm{d}x,
\end{equation}
with the infinitesimal continuum strains and relative rotations denoted respectively by
\begin{equation}\label{eq:CWQCQ}
     \varepsilon_0(x) = \operatorname{sym} \nabla v_0(x), \qquad \gamma_0(x)=\theta_0(x)-\frac{1}{2} \operatorname{curl} v_0(x).
\end{equation}
The quadratic density $W^{\delta,h}_0$ describes the infinite periodic extension of one sampled macrocell. As discussed below, invariance under superposed infinitesimal rigid motions restricts its dependence to $(\varepsilon_0,\gamma_0)$; lack of centrosymmetry allows, but does not by itself require, coupling between these measures.

\subsection{Energy form in real space}
\label{sec:energy_form}

Let us comment on the form of the effective energy density. The zeroth-order dynamical matrix has the block structure
\begin{equation}\label{eq:D0-block}
    \mathrm{D}_0^{\delta,h}(k)
    =
    \begin{pmatrix}
        \mathrm{D}_{vv}^{\delta,h}(k) & \mathrm{D}_{v\theta}^{\delta,h}(k) \\
        \mathrm{D}_{\theta v}^{\delta,h}(k) & \mathrm{D}_{\theta\theta}^{\delta,h}(k)
    \end{pmatrix},
    \qquad
    \mathrm{D}_0^{\delta,h}(k)\in\mathbb{C}^{(n+m)\times(n+m)},
\end{equation}
with $m=n(n-1)/2$ and block dimensions
\begin{equation}
    \mathrm{D}_{vv}^{\delta,h}(k)\in\mathbb{R}^{n\times n},
    \qquad
    \mathrm{D}_{v\theta}^{\delta,h}(k)\in i\,\mathbb{R}^{n\times m},
    \qquad
    \mathrm{D}_{\theta v}^{\delta,h}(k)\in i\,\mathbb{R}^{m\times n},
    \qquad
    \mathrm{D}_{\theta\theta}^{\delta,h}(k)\in\mathbb{R}^{m\times m}.
\end{equation}
Specifically, the zeroth-order limit renders the displacement block quadratic in $k$, the displacement--rotation blocks linear in $k$, and the rotational block independent of $k$. We then write
\begin{equation}\label{eq:polynomial-blocks}
    (\mathrm{D}_{vv}^{\delta,h})_{ik}(k)
    =
    P_{ijkl}\,k_jk_l,
    \qquad
    (\mathrm{D}_{v\theta}^{\delta,h})_{ip}(k)
    =
    -\,iQ_{ijp}\,k_j,
    \qquad
    (\mathrm{D}_{\theta\theta}^{\delta,h})_{pq}
    =
    K_{pq},
\end{equation}
where the dependence of the coefficients on $\delta$ and $h$ is omitted for notational simplicity. Here, repeated indices are summed over, with $i,j,k,l\in\{1,\ldots,n\}$ and $p,q\in\{1,\ldots,m\}$. Hermitian symmetry gives
\begin{equation}\label{eq:Hermitian-blocks}
    (\mathrm{D}_{\theta v}^{\delta,h})_{pi}(k)
    =
    (\mathrm{D}_{v\theta}^{\delta,h})_{ip}(k)^*
    =
    iQ_{ijp}\,k_j,
    \qquad
    (\mathrm{D}_{vv}^{\delta,h})_{ik}(k)
    =
    (\mathrm{D}_{vv}^{\delta,h})_{ki}(k),
    \qquad
    K_{pq}
    =
    K_{qp}.
\end{equation}
The coefficients $Q_{ijp}$ and $K_{pq}$ are read directly from the linear and constant blocks $\mathrm{D}_{v\theta}^{\delta,h}$ and $\mathrm{D}_{\theta\theta}^{\delta,h}$. On the other hand, the quadratic block $\mathrm{D}_{vv}^{\delta,h}$ determines only the symmetric combinations $(P_{ijkl}+P_{ilkj})/2$. Thus, for $j\neq l$, the two coefficients cannot be separated from $\mathrm{D}_{vv}^{\delta,h}(k)$ alone.

With this convention, the corresponding energy density in real space takes the form
\begin{equation}\label{eq:energy-density}
    W_0^{\delta,h}(\nabla v,\theta)
    =
    \frac12 P_{ijkl}\,v_{i,j}v_{k,l}
    +
    Q_{ijp}\,\theta_p v_{i,j}
    +
    \frac12 K_{pq}\,\theta_p\theta_q.
\end{equation}
Note that in~\eqref{eq:energy-density}, only the major-symmetric part of $P_{ijkl}$ contributes, such that $P_{ijkl}=P_{klij}$.

Let us discuss the implications of material-frame invariance. Rigid translations leave~\eqref{eq:energy-density} unchanged because the density depends on $v$ only through $\nabla v$. We therefore focus on invariance under infinitesimal rigid rotations. In three dimensions, let $\omega\in\mathfrak{so}(3)$ with axial vector $\vartheta\in\mathbb{R}^3$. We then require
\begin{equation}\label{eq:frame-invariance-3d}
    W_0^{\delta,h}(\nabla v+\omega,\theta+\vartheta)
    -
    W_0^{\delta,h}(\nabla v,\theta)
    =
    0
    \qquad
    \text{for all }
    \nabla v\in\mathbb{R}^{3\times 3},
    \quad
    \theta,\vartheta\in\mathbb{R}^3.
\end{equation}
This condition gives
\begin{equation}\label{eq:invariance-3d-summary}
    Q_{ijp}
    =
    P_{ijkl}e_{klp},
    \qquad
    K_{pq}
    =
    Q_{ijp}e_{ijq},
\end{equation}
where $e_{ijk}$ denotes the three-dimensional permutation tensor. These constraints allow us to write the energy density in terms of the infinitesimal strains and relative rotations~\eqref{eq:CWQCQ}. Specifically, we obtain (\ref{app:D0-3d})
\begin{equation}\label{eq:3d-final-energy}
    W^{\delta,h}_0(\varepsilon,\gamma)
    =
    \frac12 C_{ijkl}\varepsilon_{ij}\varepsilon_{kl}
    +
    B_{pij}\gamma_p\varepsilon_{ij}
    +
    \frac12 K_{pq}\gamma_p\gamma_q,
\end{equation}
with $
    C_{ijkl}
    =
    C_{jikl}
    =
    C_{ijlk}
    =
    C_{klij},$ 
    $B_{pij}
    =
    B_{pji},$ and
    $K_{pq}
    =
    K_{qp}.$
The coefficients $C$ and $B$ follow as
\begin{equation}
    C_{ijkl}
    =
    \frac{1}{4}
    \left(
        P_{ijkl}
        +P_{jikl}
        +P_{ijlk}
        +P_{jilk}
    \right),
    \qquad
    B_{pij}
    =
    \frac{1}{2}
    \left(
        Q_{ijp}
        +Q_{jip}
    \right).
\end{equation}
Unlike the centrosymmetric examples in~\cite{Ariza2024,Ulloa2025}, the general energy density~\eqref{eq:3d-final-energy} permits strain--relative-rotation coupling through $B_{pij}$. This tensor vanishes for a centrosymmetric cell but need not be nonzero in every non-centrosymmetric realization. This coupling is governed by the symmetric part of $Q_{ijp}$ in $(i,j)$, while its skew-symmetric part contributes to the micro-rotational stiffness through~\eqref{eq:invariance-3d-summary}.

In the two-dimensional case, let $\omega\in\mathfrak{so}(2)$ with axial angle $\vartheta\in\mathbb{R}$. Using Greek indices $\alpha,\beta,\mu,\nu\in\{1,2\}$, the analogous frame invariance condition,
\begin{equation}\label{eq:frame-invariance-2d}
    W_0^{\delta,h}(\nabla v+\omega,\theta+\vartheta)
    -
    W_0^{\delta,h}(\nabla v,\theta)
    =
    0
    \qquad
    \text{for all }
    \nabla v\in\mathbb{R}^{2\times 2},
    \quad
    \theta,\vartheta\in\mathbb{R},
\end{equation}
yields the constraints
\begin{equation}\label{eq:invariance-2d-summary}
    Q_{\alpha\beta}
    =
    P_{\alpha\beta 12}
    -
    P_{\alpha\beta 21},
    \qquad
    K
    =
    Q_{12}
    -
    Q_{21},
\end{equation}
leading to the effective energy density (\ref{app:D0-planar})
\begin{equation}\label{eq:2d-final-energy}
    W^{\delta,h}_0(\varepsilon,\gamma)
    =
    \frac12 C_{\alpha\beta\mu\nu}
    \varepsilon_{\alpha\beta}\varepsilon_{\mu\nu}
    +
    B_{\alpha\beta}\gamma\varepsilon_{\alpha\beta}
    +
    \frac12 K\gamma^2.
\end{equation}
Here, denoting the scalar rotation by $\theta$, we have
\begin{equation}
    \varepsilon_{\alpha\beta}(v)
    =
    \frac12\left(v_{\alpha,\beta}+v_{\beta,\alpha}\right),
    \qquad
    \gamma
    =
    \theta-\frac12\operatorname{curl}v
    =
    \theta-\frac{v_{2,1}-v_{1,2}}{2},
\end{equation}
while the coefficients $C$ and $B$ follow as
\begin{equation}
    C_{\alpha\beta\mu\nu}
    =
    \frac{1}{4}
    \left(
        P_{\alpha\beta\mu\nu}
        +P_{\beta\alpha\mu\nu}
        +P_{\alpha\beta\nu\mu}
        +P_{\beta\alpha\nu\mu}
    \right),
    \qquad
    B_{\alpha\beta}
    =
    \frac{1}{2}
    \left(
        Q_{\alpha\beta}
        +Q_{\beta\alpha}
    \right).
\end{equation}
Again, only the symmetric part of $Q_{\alpha\beta}$ appears in the coupling term, while its skew-symmetric part contributes to the micro-rotational stiffness through~\eqref{eq:invariance-2d-summary}. The full two-dimensional local energy is described by six independent components of $C_{\alpha\beta\mu\nu}$, three independent components of $B_{\alpha\beta}$, and the scalar $K$.

\subsection{Statistical approximation of the aperiodic response}\label{sec:estimation}

The preceding analysis yields the continuum energy $E_0^{\delta,h}$ for each $h$-periodic realization $\delta$. We now let $\delta$ be random and consider the statistical behavior of the resulting ensembles for increasing values of $h$. For a stationary, ergodic perturbation field, a deterministic infinite-volume response is expected under appropriate stability and integrability assumptions~\cite{Milton2002,Torquato2002,Bourgeat2004,gloria2015quantification,Haberland2024}. We study its approximation by finite macrocells, without asserting a general convergence theorem for the present frame class. The two limits are taken conceptually in sequence: $\epsilon\to0$ for a fixed macrocell, followed by $h\to\infty$.

Independent nodal perturbations make elementary geometric statistics increasingly representative as $N_h=h^nN$ grows. This statistical concentration alone does not imply convergence of effective stiffnesses, because the latter also depend on how the network redistributes load through global equilibrium.

For a prescribed $h$, let $(\delta(\nu))_{\nu=1}^{N_h}$ be independent perturbations with $\delta(\nu)\sim P_{\alpha(\nu)}$. The ensemble average of a quantity $\Box$ is
\begin{equation}
    \langle \Box \rangle
    =
    \int_{\mathbb{R}^{nN_h}}
        \Box(\delta)
        \prod_{\nu=1}^{N_h}
        \mathrm{d}P_{\alpha(\nu)}(\delta(\nu)).
    \label{eq:stat-brackets}
\end{equation}
For a finite ensemble of $N_\delta$ independent realizations, this quantity is approximated by the sample average
\begin{equation}
    \langle\Box\rangle
    \approx
    \langle\Box\rangle_{N_\delta}
    =
    \frac{1}{N_\delta}\sum_{i=1}^{N_\delta}\Box(\delta^{(i)}).
    \label{eq:sample-average}
\end{equation}

Taking the average of the realization-wise optimal energies in~\eqref{eq:lim} gives
\begin{equation}
    \left\langle m(E_0^{\delta,h};f_0)\right\rangle
    =
    -\frac{1}{(2\pi)^n}
    \int_{\mathbb{R}^n}
        \frac12
        \left\langle\mathrm{D}_0^{\delta,h}(k)^{-1}\right\rangle
        \hat{f}_0(k)\cdot\hat{f}_0^*(k)
    \,\mathrm{d}k.
    \label{eq:stat-dual}
\end{equation}
The statistically averaged energy is characterized by the deterministic dynamical matrix
\begin{equation}
    \mathrm{D}_0^h(k)
    =
    \left\langle \mathrm{D}_0^{\delta,h}(k)^{-1}\right\rangle^{-1}.
    \label{eq:D0-h}
\end{equation}
The inverse inside the ensemble average is generally a rational function of $k$, so $\mathrm{D}_0^h$ need not retain the polynomial $k$-dependence of a local micropolar energy at finite $h$. Equation~\eqref{eq:D0-h} characterizes the ensemble-averaged minimum energy for a prescribed loading, not necessarily a local material law formed by averaging coefficients. For comparison, define the coefficient average
\begin{equation}
    \bar{\mathrm{D}}_0^h(k)
    =
    \left\langle \mathrm{D}_0^{\delta,h}(k)\right\rangle.
    \label{eq:D0-bar}
\end{equation}
For positive-definite dynamical matrices (at fixed nonzero $k$), the matrix harmonic--arithmetic mean inequality gives
\begin{equation}\label{eq:matrix-means-bound}
    \mathrm{D}_0^h(k)\preceq\bar{\mathrm{D}}_0^h(k),
\end{equation}
where $A\preceq B$ means that $B-A$ is positive semidefinite. Thus, replacing the average of inverses by the inverse of the average generally produces a stiffer response. For any scalar sampled quantity with finite variance, the standard error of its sample mean decreases as $N_\delta^{-1/2}$; the systematic macrocell bias does not disappear by increasing $N_\delta$ alone.
One can show that for independent zero-mean Gaussian perturbations with standard deviation $\sigma$, the Taylor expansion of $\bar{\mathrm{D}}_0^h$ and the Neumann expansion of $\mathrm{D}_0^h$ differ at order $\sigma^2$ by a quadratic term in the first derivatives of $\mathrm{D}_0^{\delta,h}$ with respect to the perturbations (\ref{app:Neumann}). This term contains a dynamical-matrix inverse and is generally of the same $O(\sigma^2)$ order as the retained correction. In section~\ref{sec:effective}, for $h=1$, we deliberately omit it and evaluate~\eqref{eq:D0-bar} analytically. The resulting closed-form coefficients are therefore second-order approximations to the coefficient average, not second-order-exact expressions for the average minimized energy. For the remaining cases, we instead evaluate the ensemble average of the optimal energies~\eqref{eq:stat-dual} numerically, solving the continuum problem for $N_\delta$ independent realizations and applying the sample average~\eqref{eq:sample-average}. These sample estimates are used to assess changes with increasing $h$ over the range tested.

Note that $\mathrm{D}_0^h$ and $\bar{\mathrm{D}}_0^h$ are deterministic when the average~\eqref{eq:stat-brackets} is taken over the full ensemble. Yet, at finite $h$, both retain a systematic periodization error arising from artificial long-range correlations. Moreover, using the sample average~\eqref{eq:sample-average} introduces an additional random error associated with finite $N_\delta$. This distinction is analogous to the error decomposition established by~\citet{gloria2015quantification} for periodized approximations of homogenized coefficients in random media; therein, the empirical estimator is a direct sample average of the coefficients, corresponding to $\langle \mathrm{D}_0^{\delta,h}(k)\rangle_{N_\delta}$.

\section{Effective properties of 45$^\circ$-square lattices}\label{sec:effective}

Consider a reference periodic metamaterial in two-dimensional space, formed by a $45^\circ$-square lattice (Figure~\ref{fig-2d_semidisordered}). The zeroth-order energy derived in section~\ref{sec:contlim} reads
\begin{equation}\label{eq:ener_func_2d_x}
E_0^{\delta,h}(v,\theta)
=
\int_\Omega
W_0^{\delta,h}\big(\varepsilon(v),\gamma\big)\,{\rm d}x,
\qquad
W_0^{\delta,h}(\varepsilon,\gamma)
=
\frac12
C_{\alpha\beta\mu\nu}
\varepsilon_{\alpha\beta}\varepsilon_{\mu\nu}
+
B_{\alpha\beta}
\gamma\varepsilon_{\alpha\beta}
+
\frac12
K\gamma^2,
\end{equation}
recalling that $\delta$ denotes one realization of the nodal perturbation field in an $h$-periodic macrocell, with corresponding effective properties $C_{\alpha\beta\mu\nu}$, $B_{\alpha\beta}$, and $K$.
For a prescribed loading $f_0$, the corresponding minimum energies are averaged over the perturbation ensemble as discussed in section~\ref{sec:estimation}.

Henceforth, the perturbation components $\delta_i$ are normalized by the elementary-cell size $\sqrt{2}L$ and are sampled independently from $\mathcal{N}(0,\sigma^2)$; the computations presuppose that the sampled geometries remain admissible. Let us first examine the special $1$-periodic case and then consider larger periodic macrocells.

\begin{example}[1-periodic case]
	For $h=1$, each realization comprises a periodic lattice with a non-centrosymmetric unit cell containing a single perturbed internal joint (Figure~\ref{fig:semi_disordered_examples_square}a). Applying~\eqref{eq:Dexp} and \eqref{eq:neumann_averaging} to $\mathrm{D}_0^{\delta,1}(k)$ and neglecting the quadratic term involving first derivatives in the Neumann expansion gives
	\begin{equation}
	\mathrm{D}_0^1(k,\sigma)
	\approx
	\bar{\mathrm{D}}_0^1(k,\sigma)
	=
	\mathrm{D}_0(k,0)
	+
	\frac{\sigma^2}{2}
	\left.
	\sum_{i=1}^{2}
	\frac{\partial^2 \mathrm{D}^{\delta,1}_0(k)}{\partial \delta_i^2}
	\right|_{\delta=0}
	+O(\sigma^4),
	\label{eq:neumann_averaging_2}
	\end{equation}
	where the superscript $1$ refers to $h=1$. By the reflection symmetries of the present centered, isotropic perturbation law, the coupling vanishes in the coefficient average. Accordingly, the approximating $1$-periodic energy density is
	\begin{equation}
	W_0^1(\varepsilon,\gamma;\sigma)
	=
	\frac12
	C_{\alpha\beta\mu\nu}(\sigma)
		\varepsilon_{\alpha\beta}\varepsilon_{\mu\nu}
	+
	\frac12
	K(\sigma)\gamma^2.
	\end{equation}
	Keeping the first two terms in the Taylor expansion~\eqref{eq:neumann_averaging_2}, the effective moduli follow in Voigt form as
	\begin{equation}
	    \begin{aligned}
	    C_{11}
	    &=
	    \frac{
	        \left(12EI+EA L^2\right)^2
	        -
	        \left(12EI-EA L^2\right)
	        \left(300EI-EA L^2\right)\sigma^2
	    }{
	        24EI L^3+2EA L^5
	    }
	    =
	    C_{22},
	    \\[10pt]
	    C_{12}
	    &=
	    \frac{
	        \left(12EI-EA L^2\right)
	        \left[
	            EA L^2\left(-1+\sigma^2\right)
	            +
	            12EI\left(-1+25\sigma^2\right)
	        \right]
	    }{
	        24EI L^3+2EA L^5
	    },
	    \\[10pt]
	    C_{33}
	    &=
	    \frac{
	        EA
	        \left[
	            EA L^2\left(1-9\sigma^2\right)
	            +
	            12EI\left(1+9\sigma^2\right)
	        \right]
	    }{
	        24EI L+2EA L^3
	    } ,
	    \end{aligned}
	    \label{eq:xcoeffs}
	\end{equation}
	while the micro-rotational stiffness reads
	\begin{equation}
	    K
	    =
	    \frac{
	        24EI
	        \left[
	            EA L^2\left(1+\sigma^2\right)
	            +
	            6EI\left(2+\sigma^2\right)
	        \right]
	    }{
	        12EI L^3+EA L^5
	    } .
	    \label{eq:xcoeffkappa}
	\end{equation}
	The coefficient-averaged energy retains the fourfold (square) symmetry of the reference lattice, and its scalar micropolar stiffness is rotationally invariant.
	\hfill$\square$
\end{example}

We emphasize that the closed-form expressions in the example above correspond to the $1$-periodic case. For larger $h$, the macrocell contains many independently perturbed joints, and the statistical average in~\eqref{eq:D0-h} is generally not available in closed form. We therefore generate independent perturbation realizations $\delta$ of the $h$-periodic macrocell, determine $C_{\alpha\beta\mu\nu}$, $B_{\alpha\beta}$, and $K$ for each realization, and average the corresponding minimized energies. The following examples compare these homogenized model predictions with the corresponding discrete lattice simulations.

\section{Verification with direct numerical simulations}\label{sec:verification}

In this section, we compare responses obtained from the homogenized models with those of fully aperiodic discrete metastructures. To distinguish the effects of periodization and scale separation, we independently vary the integer $h$ and the length ratio $\epsilon$.

First, we solve a force-controlled problem, comparing the results of continuum finite element simulations with the corresponding discrete counterparts. Second, we use the homogenized coefficients to estimate the compliance of a double-cantilever beam (DCB). In both settings, the parent structure is the $45^\circ$-square lattice, with $EA=30$~N, $EI=0.01$~N~mm$^2$, and reference bar length $L=\sqrt{2}/2$~mm. All ensemble results employ 100 realizations. Independent Gaussian perturbations are sampled throughout the specimen for the discrete models, without periodicity, and within $h$-periodic RVEs for the homogenized models. The DCB analysis further includes a 1-periodic benchmark, in which only the internal joint of the unit cell is perturbed, to validate the corresponding closed-form coefficients.

\subsection{Body-force problem}\label{sec:bodyforce}

\begin{figure}[b!]
    \centering
    \includeinkscape[scale=0.8]{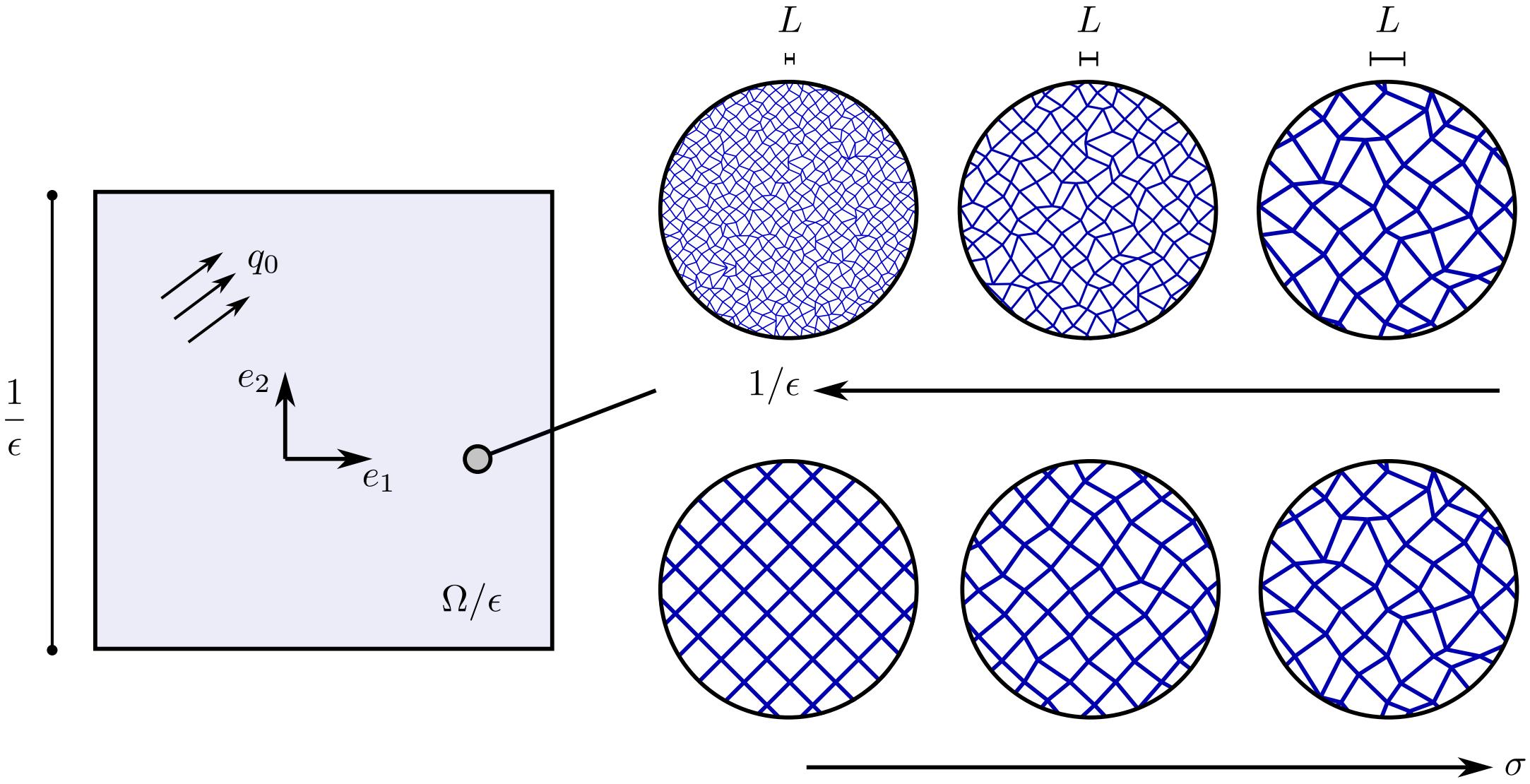}
    \caption{BVP of the square sample with a $45^\circ$-square lattice at increasing disorder SD $\sigma$ and decreasing scaling factor~$\epsilon$.}
    \label{fig:bvp}
\end{figure}

Consider a square sample, $\Omega=(0,1)^2$, subjected to a spatially varying body force (Figure~\ref{fig:bvp})
\begin{equation}
    \begin{aligned}
        q_0=&\left[\sin(2\pi x_1)\cos(2\pi x_2)-1.5\cos(2\pi x_1)\sin(2\pi x_2)\right]e_1 \\
           + &\left[\cos(2\pi x_1)\sin(2\pi x_2)+1.2\sin(2\pi x_1)\cos(2\pi x_2)\right]e_2.
    \end{aligned}
    \label{eq:bforce}
\end{equation}
For numerical uniqueness, all degrees of freedom at a central joint (and the corresponding continuum finite-element node) are fixed, removing rigid-body motions. This is a discrete numerical pinning convention. The continuum problem, characterized by the energy functional~\eqref{eq:ener_func_2d_x} for each $h$-periodic realization, is discretized using standard finite elements and implemented in the open-source \texttt{FEniCS} environment. The discrete specimen contains $1/\epsilon$ elementary cells along each coordinate direction, modeled using linear Euler--Bernoulli beam elements.

\begin{figure}[t!]
    \centering 
    \includegraphics[width=0.8\textwidth]{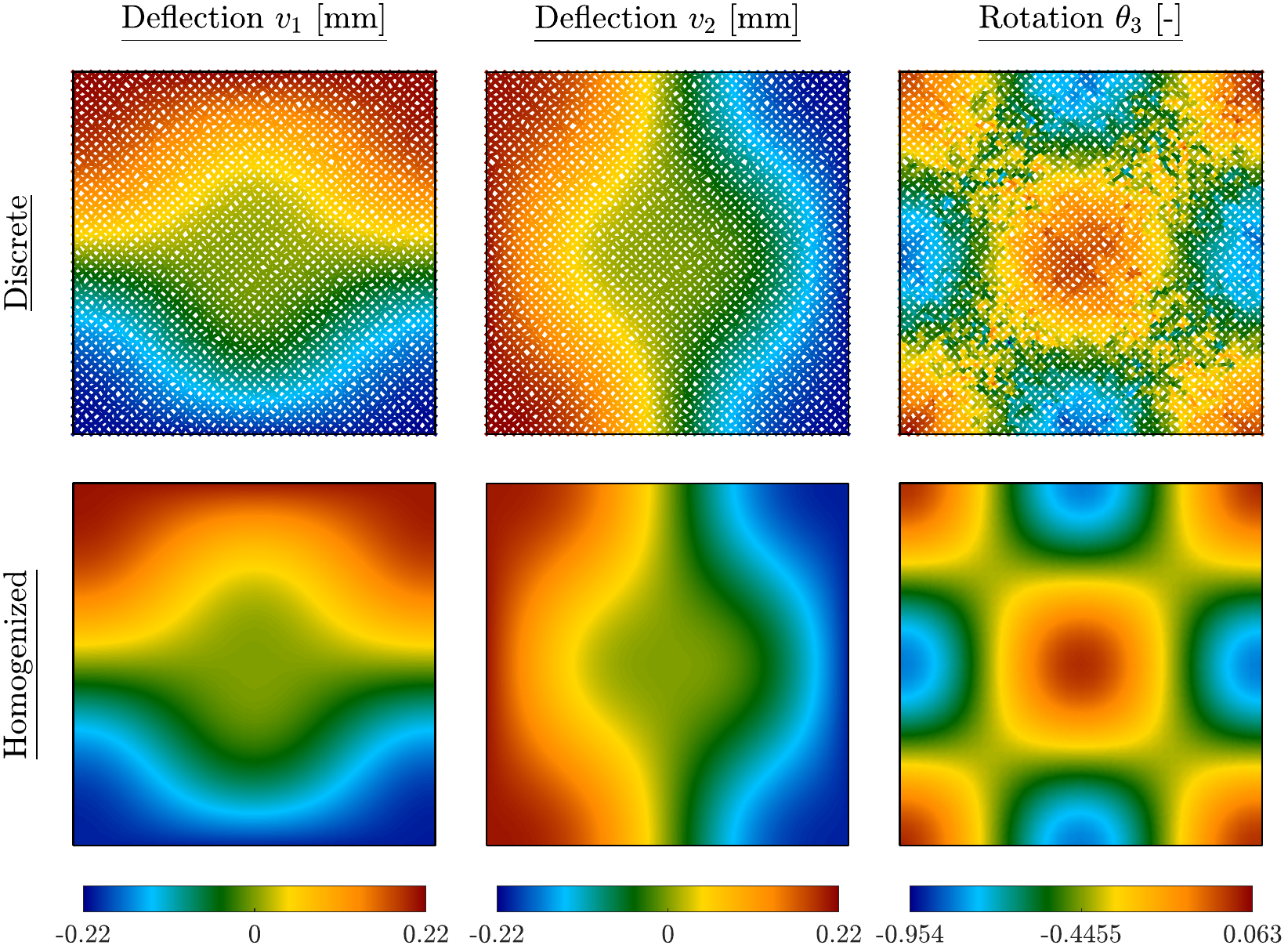}
    \caption{Kinematics of the square sample with a disordered $45^\circ$-square lattice, disorder SD $\sigma=0.1$, under body forces~\eqref{eq:bforce}. We compare the deflections $(v_1,v_2)$ and rotations $\theta_3$ of single realizations of the discrete metastructure at $1/\epsilon=40$ (top) and the homogenized continuum model at $h=25$ (bottom).}
    \label{fig:x_kin}
\end{figure}

At disorder level $\sigma=0.1$, Figure~\ref{fig:x_kin} compares representative displacement and rotation fields from one fully aperiodic discrete realization at $1/\epsilon=40$ with those obtained from the continuum model. The latter uses effective coefficients computed from a single realization of a $25$-periodic RVE (the results obtained from other realizations are visually similar). We observe excellent agreement in the overall patterns of all three kinematic fields. Note that the discrete fields retain cell-scale fluctuations, as expected from the random perturbations, while the continuum fields provide a smooth representation.

\begin{figure}[b!]
\begin{center}
\begin{tabular}{cc}
\begin{overpic}[width=0.46\textwidth]{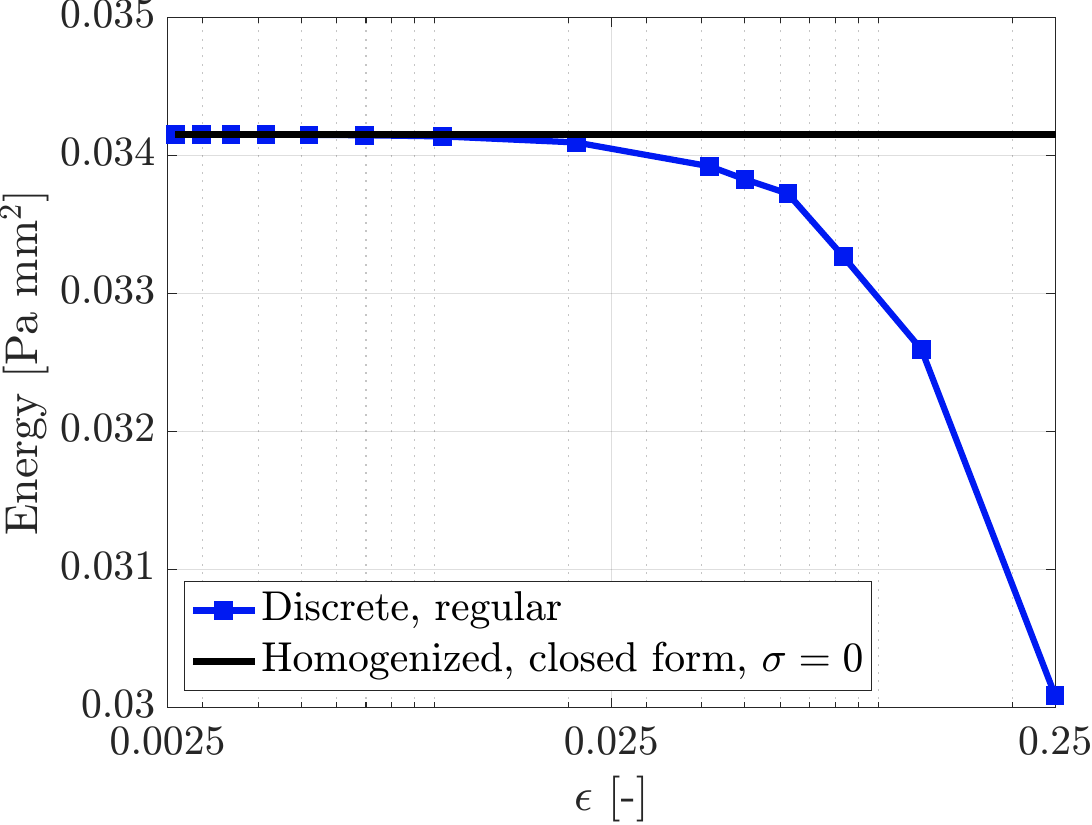}
    \put(0,2){\small{(a)}}
\end{overpic} &
\begin{overpic}[width=0.46\textwidth]{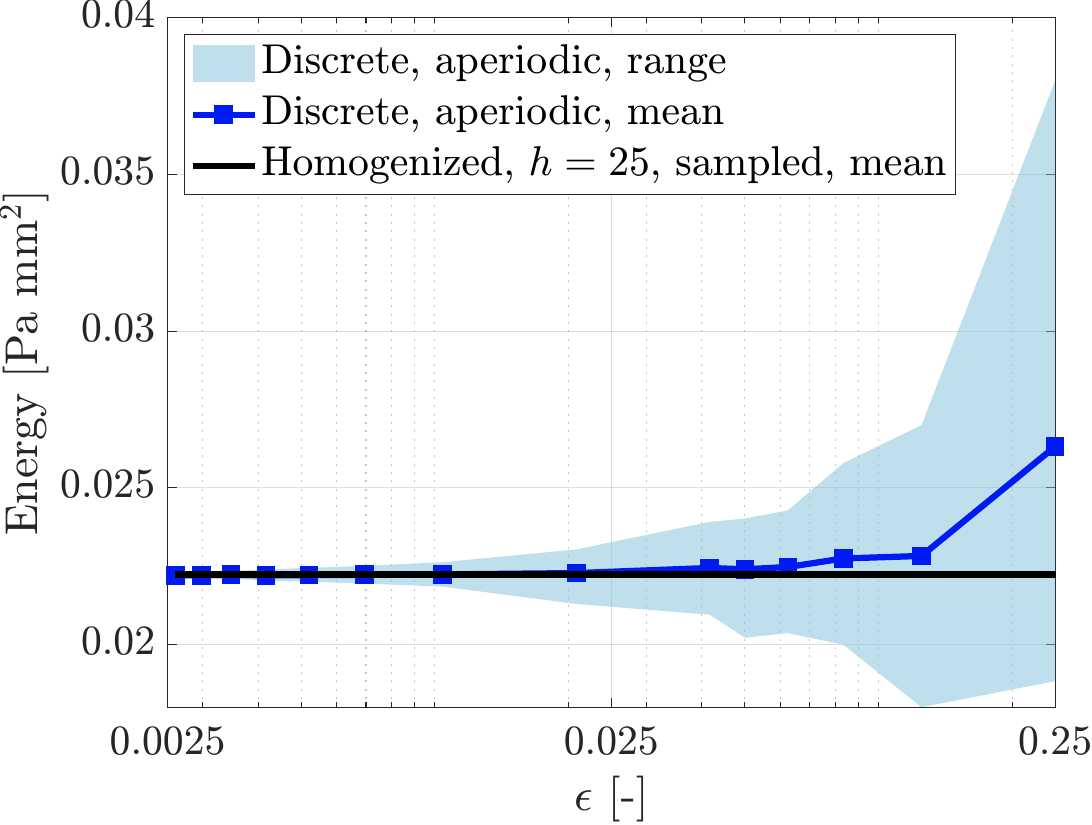}
    \put(0,2){\small{(b)}}
\end{overpic}
\end{tabular}
\end{center}
\vspace*{-1em}
    \caption{Energy convergence as $\epsilon\to0$ for the square sample under the body force~\eqref{eq:bforce}. (a) Regular $45^\circ$-square lattice, comparing the discrete energy with its closed-form continuum limit. (b) Disordered lattice with $\sigma=0.1$, comparing the fully aperiodic discrete energies with the mean continuum energy obtained from coefficient realizations of $25$-periodic RVEs.}
    \label{fig:conv0}
\end{figure}

\begin{figure}[t!]
\vspace*{1em}
\begin{center}
\begin{tabular}{cc}
\begin{overpic}[width=0.46\textwidth]{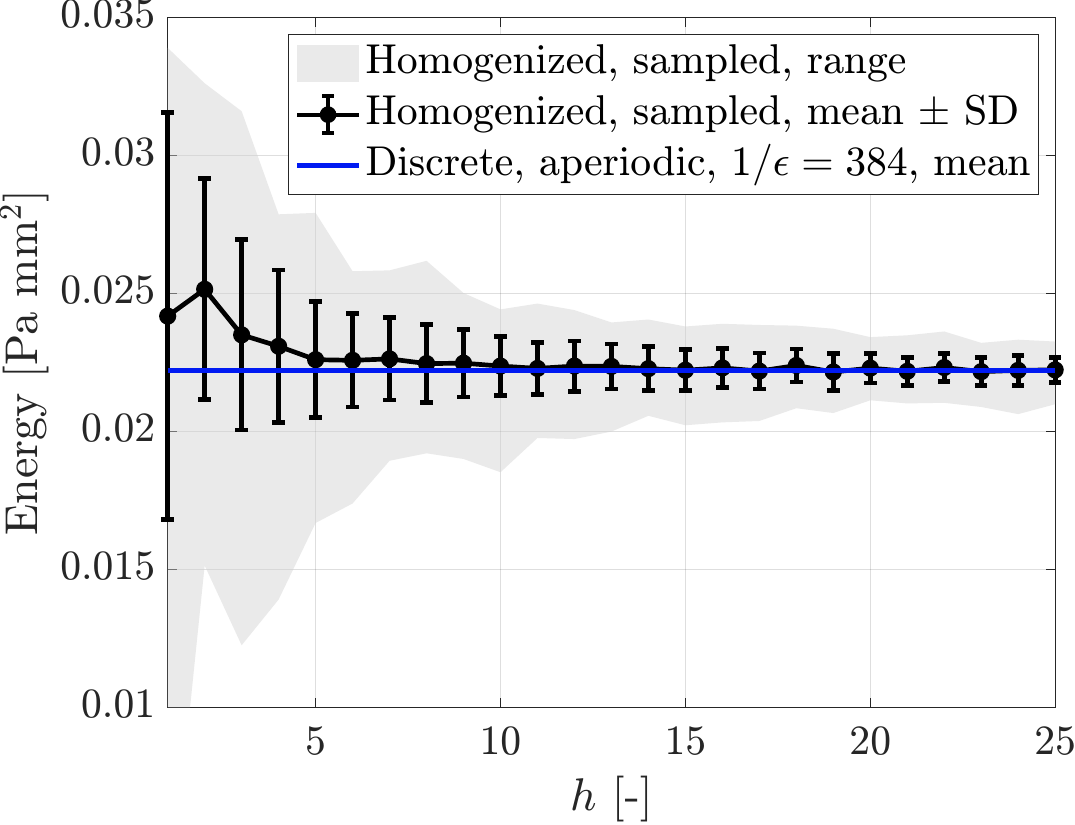}
    \put(0,2){\small{(a)}}
\end{overpic} &
\begin{overpic}[width=0.46\textwidth]{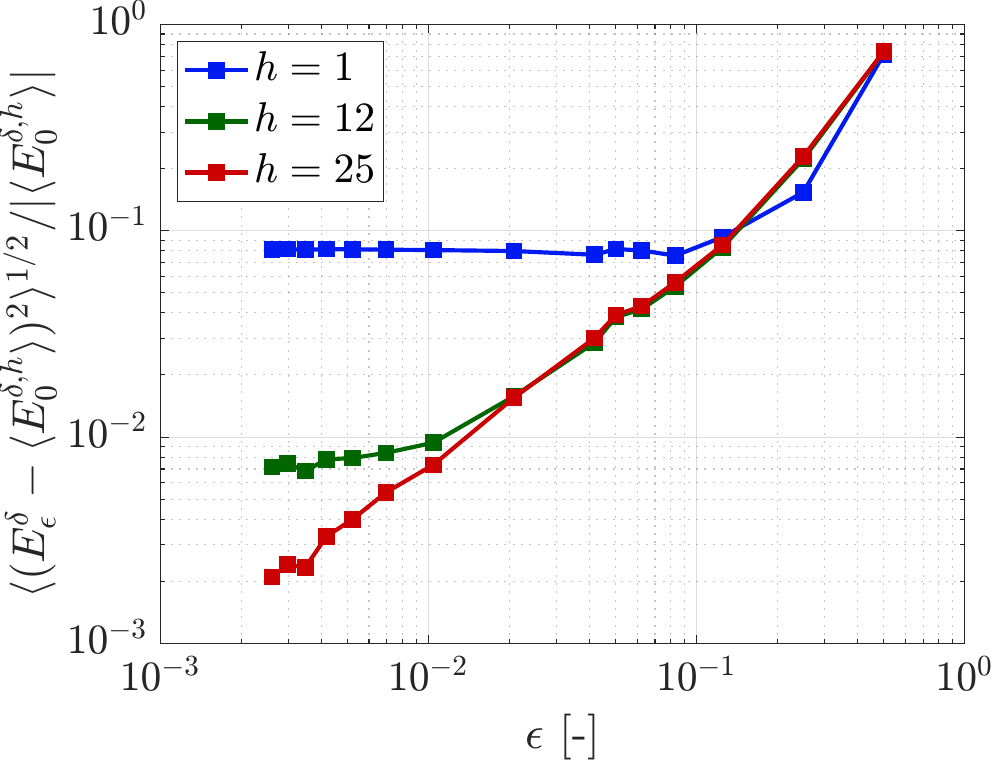}
    \put(0,2){\small{(b)}}
\end{overpic}
\end{tabular}
\end{center}
\vspace*{-1em}
    \caption{Comparison of continuum and fully aperiodic discrete energies for $\sigma=0.1$ under the body force~\eqref{eq:bforce}. (a) Mean, standard deviation, and range of the continuum energies obtained from individual coefficient realizations for increasing $h$, compared with the mean discrete energy at $1/\epsilon=384$. (b) Relative RMSE of the discrete energies with respect to the mean continuum energy for $h=1,12,25$ as $\epsilon\to0$.}
    \label{fig:conv2}
\end{figure}

We assess convergence through the statistics of the optimal potential energy in the sense of~\eqref{eq:sample-average}--\eqref{eq:stat-dual}. Figure~\ref{fig:conv0}a first verifies the implementation for the regular lattice using the analytical coefficients~\eqref{eq:xcoeffs}--\eqref{eq:xcoeffkappa} evaluated at $\sigma=0$. As expected, the discrete energy converges to the homogenized value as $\epsilon\to0$. For the disordered lattice, Figure~\ref{fig:conv0}b shows that the spread of the discrete energies decreases with $\epsilon$, while their mean approaches the value obtained by averaging the continuum energies over the coefficient realizations for $h=25$. The decrease is consistent with self-averaging as the number of independently perturbed cells grows; the finite-size data do not by themselves establish an ergodic limit. The agreement between the means indicates that the periodized RVE with $h=25$ provides a close approximation to the aperiodic~response.

The effect of the macrocell size is isolated in Figure~\ref{fig:conv2}. For small $h$, the continuum energies obtained from individual coefficient realizations exhibit substantial variability, and their mean visibly differs from the mean energy of the finest discrete simulations. Both the variability and the deviation of the means decrease as $h$ increases. Figure~\ref{fig:conv2}b further shows that the error obtained with $h=1$ approaches a plateau as $\epsilon$ decreases, whereas the errors obtained with $h=12$ and $h=25$ continue to decrease over the tested values of $\epsilon$. At a fixed finite $h$, a residual discrepancy is generally expected after the scale-separation error has diminished, because periodic repetition retains a macrocell bias. For this loading and the investigated disorder level, $h=25$ gives a close approximation to the aperiodic mean.

\subsection{Compliance of double-cantilever beams}

We next evaluate the compliance of double-cantilever beam (DCB) specimens in two settings. First, we consider a $1$-periodic benchmark to assess the closed-form coefficients derived in section~\ref{sec:effective}. Then, we approximate the response of fully aperiodic specimens using coefficient realizations from $25$-periodic RVEs. In both cases, we assess the change in compliance with disorder level $\sigma$.

To obtain the effective in-plane stiffness used in the DCB compliance estimate, we first eliminate the relative rotation from~\eqref{eq:2d-final-energy}. In the absence of applied body moments, the relative rotation at equilibrium follows as
\begin{equation}
    \gamma_{\rm eq}
    =
    -
    \frac{B_{\alpha\beta}}{K}\varepsilon_{\alpha\beta}
\end{equation}
and yields a condensed energy density 
\begin{equation}\label{eq:2d-condensed-energy}
    W^{\delta,h}_{0}(\varepsilon,\gamma_{\rm eq})
    =
    \frac12D_{\alpha\beta\mu\nu}
    \varepsilon_{\alpha\beta}\varepsilon_{\mu\nu},
\end{equation}
where
\begin{equation}\label{eq:2d-condensed-stiffness}
    D_{\alpha\beta\mu\nu}
    =
    C_{\alpha\beta\mu\nu}
    -
    \frac{B_{\alpha\beta}B_{\mu\nu}}{K}.
\end{equation}
This is the Schur complement of the rotational stiffness. Completing the square shows directly that
\begin{equation}
W^{\delta,h}_0(\varepsilon,\gamma)
=\frac12D_{\alpha\beta\mu\nu}\varepsilon_{\alpha\beta}\varepsilon_{\mu\nu}
+\frac K2\left(\gamma+\frac{B_{\alpha\beta}\varepsilon_{\alpha\beta}}{K}\right)^2.
\end{equation}
For a stable material with $K>0$, nonnegative energy requires the condensed tensor $D$ to be positive semidefinite (positive definite in a non-degenerate in-plane elastic response). We denote by $D_{ij}$ and $S_{ij}$ the Voigt components of $D_{\alpha\beta\mu\nu}$ and its inverse, respectively.

\begin{figure}[t!]
    \small
    \centering
    \includeinkscape[scale=0.85]{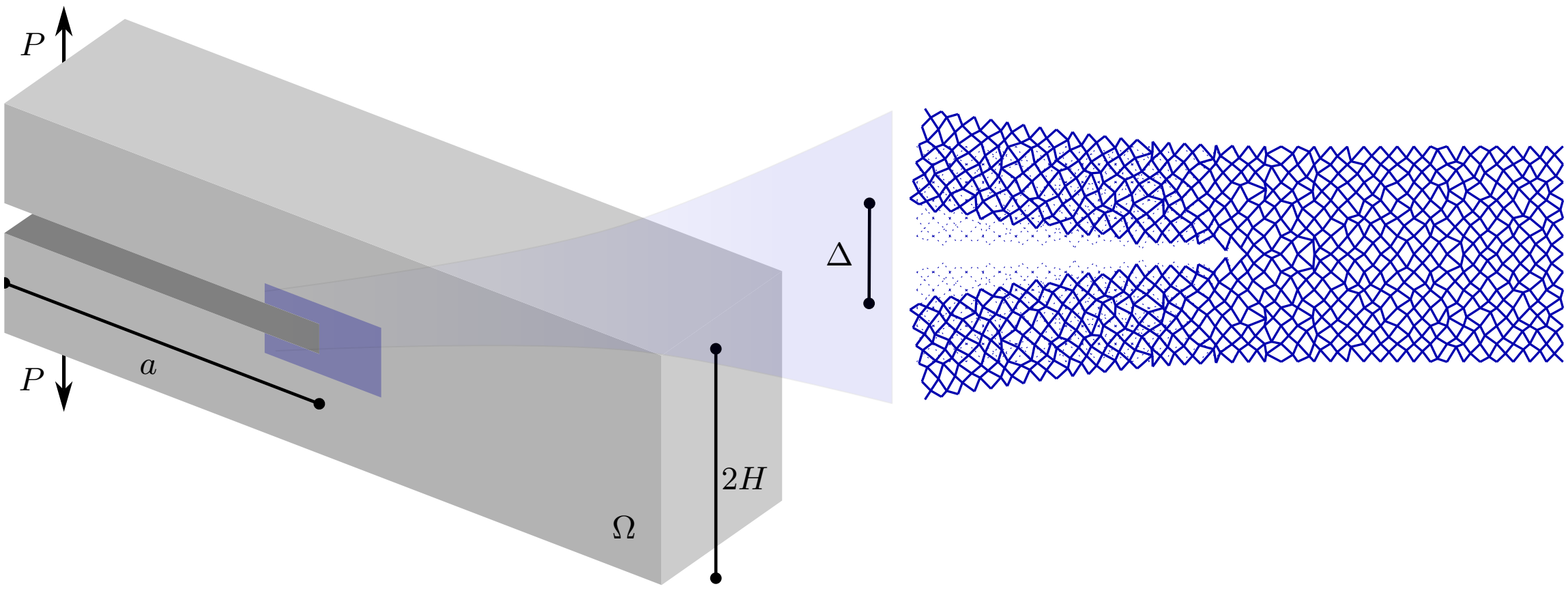}
    \vspace{1em}
    \caption{Plane-strain DCB with a $45^\circ$-square lattice.}
    \label{fig:DCB_bvp}
\end{figure}

Consider now a DCB configuration for the metastructure (Figure~\ref{fig:DCB_bvp}). Within a slender-beam approximation, neglecting shear deformation and local crack-tip and boundary-layer corrections, the opening compliance of a specimen with crack length $a$ and height $2H$ under wedging load $P$ is estimated by
\begin{equation}
    C^\delta
    =
    \frac{\Delta}{P}
    =
    \frac{8a^3}{Y^\delta H^3},
    \qquad
    Y^\delta
    =
    \frac{1}{S_{11}},
    \label{eq:Ydelta}
\end{equation}
where $\Delta$ is the crack-opening displacement and $Y^\delta$ is the effective Young's modulus in the beam direction under uniaxial stress. The superscript $\delta$ is retained to distinguish quantities associated with a perturbed realization from those of the reference regular lattice, denoted by a superscript $0$. The normalized compliance then follows as
\begin{equation}
    \frac{C^\delta}{C^0}
    =
    \frac{Y^0}{Y^\delta}.
    \label{eq:grat}
\end{equation}
Letting $C^\sigma=\left\langle C^\delta \right\rangle$ for a prescribed disorder level $\sigma$, we write the mean compliance ratio as
\begin{equation}
    \frac{C^\sigma}{C^0}
    =
    \left\langle\frac{Y^0}{Y^\delta}\right\rangle.
    \label{eq:3fwc}
\end{equation}

In both cases considered below, the mean compliance ratio~\eqref{eq:3fwc} is estimated by averaging the realization-dependent compliance ratios. For the $1$-periodic benchmark that follows, the closed-form coefficients~\eqref{eq:xcoeffs}--\eqref{eq:xcoeffkappa} additionally provide a closed-form approximation.

\subsubsection{1-periodic case}

In contrast to the example in section~\ref{sec:bodyforce}, in the present example, we also impose $1$-periodicity on the discrete lattices used for comparison. Thus, both discrete and continuum models are based on the same class of structures in which only the internal joint of the primitive cell is periodically perturbed (Figure~\ref{fig:semi_disordered_examples_square}a). This setting provides a direct assessment of the closed-form approximation derived below.

The closed-form effective properties~\eqref{eq:xcoeffs}--\eqref{eq:xcoeffkappa}, together with~\eqref{eq:2d-condensed-stiffness}, give an in-plane stiffness tensor with cubic symmetry, such that $D_{11}=D_{22}$ and $D_{13}=D_{23}=0$. The corresponding axial modulus in the beam direction reads
\begin{equation}
    Y^\sigma
    =
    D_{11}
    -
    \frac{D_{12}^2}{D_{11}}.
\end{equation}
Using these averaged coefficients in the slender-beam formula gives the following closed-form approximation to the mean compliance ratio:
\begin{equation}
    \frac{C^\sigma}{C^0}
    \approx
    \frac{Y^0}{Y^\sigma}
    =
    \frac{
        (1+\lambda^2)^2
        -
        (\lambda^4-26\lambda^2+25)\sigma^2
    }{
        \left[
            1+\lambda^2+\sigma^2-\lambda^2\sigma^2
        \right]
        \left[
            1+\lambda^2+25(\lambda^2-1)\sigma^2
        \right]
    },
    \label{eq:h-lambda}
\end{equation}
where we have used the slenderness parameter $\lambda = {L}/{\sqrt{12I/A}}$.

In general, the compliance averaged over realizations is not the compliance evaluated at averaged moduli: for $Y^\delta>0$, Jensen's inequality gives $\langle1/Y^\delta\rangle\geq1/\langle Y^\delta\rangle$. This contributes to the difference between the closed-form estimate and the sample average, particularly when realization-to-realization fluctuations are appreciable.

\begin{figure}[t!]
\begin{center}
\begin{tabular}{cc}
\begin{overpic}[width=0.46\textwidth]{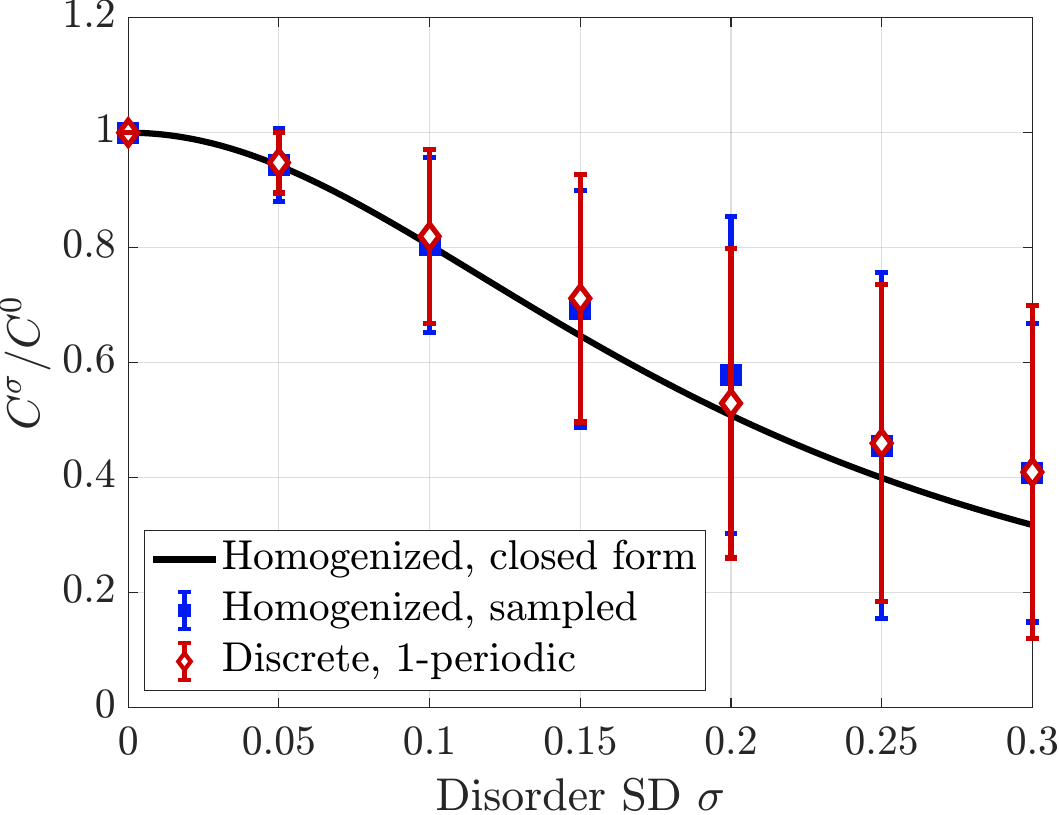}
\end{overpic} &
\begin{overpic}[width=0.46\textwidth]{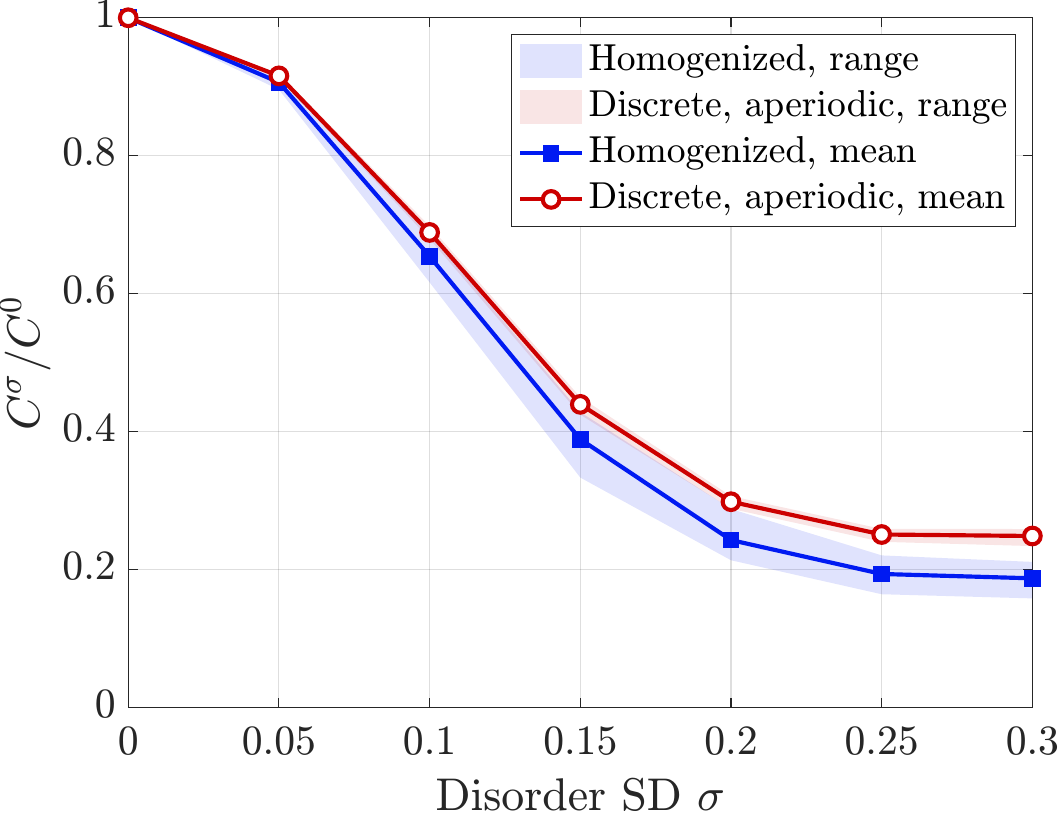}
\end{overpic}
\end{tabular}
\end{center}
    \caption{Compliance ratio of DCBs with $45^\circ$-square lattices. (a) 1-periodic benchmark with one perturbed internal joint per cell, comparing the analytical result, sampled homogenized coefficients, and periodic discrete simulations. (b) Results for aperiodic lattices, comparing the sampled $h=25$ homogenized prediction with fully aperiodic discrete simulations.}
    \label{fig:DCB_comparison}
\end{figure}

Figure~\ref{fig:DCB_comparison}a shows a monotonic decrease in compliance for all three results, i.e., a stiffening of the DCB with increasing $\sigma$. The mean obtained from the realization-dependent homogenized coefficients closely follows that of the $1$-periodic discrete simulations. The closed-form expression~\eqref{eq:h-lambda} also remains close to both means, with a tendency to underestimate the compliance as $\sigma$ increases beyond the low-perturbation regime assumed in the expansion~\eqref{eq:neumann_averaging_2}. Note that the spread among realizations increases substantially with $\sigma$, as expected for $1$-periodic structures whose geometries become increasingly different as the perturbation amplitude grows.

\subsubsection{$h$-periodic case}

We now assess the $h$-periodic approximation against fully aperiodic discrete lattices. Taking $h=25$, for each realization, we form the in-plane stiffness matrix according to~\eqref{eq:2d-condensed-stiffness}, invert it, and determine $Y^\delta$ from~\eqref{eq:Ydelta}. The mean compliance ratio is then obtained using the sample version of~\eqref{eq:3fwc}.

Figure~\ref{fig:DCB_comparison}b addresses the fully disordered lattice. The agreement is close at small disorder levels, and both results show a monotonic reduction in compliance as $\sigma$ increases. At larger disorder levels, the mean obtained from the $25$-periodic RVEs increasingly underestimates the discrete compliance. The sampled spread among homogenized realizations is small, suggesting that finite-ensemble variability is not the primary source of this discrepancy. Likely contributions include finite-macrocell bias and the use of a bulk modulus in a slender-beam estimate for a finite, discrete cracked specimen. These contributions are not separately quantified here. Nevertheless, the $25$-periodic approximation captures the overall trend and magnitude of the compliance reduction.

\section{Conclusions and perspectives}

We have extended the variational homogenization of frame lattices to geometrically disordered structures generated by random perturbations of the joint locations. Finite realizations of the perturbations are periodized over macrocells of increasing size while preserving the lattice connectivity. At fixed $h$, the discrete-to-continuum limit is obtained realization by realization and yields a generalized continuum energy whose effective properties depend on the sampled geometry. In particular, the loss of centrosymmetry of a finite RVE introduces coupling between the macroscopic strain and relative rotation. The aperiodic response is approximated by averaging the realization-wise optimal energies over finite periodized RVEs of increasing size. This construction separates the continuum limit controlled by $\epsilon$ from the approximation of the aperiodic medium controlled by $h$. 

For perturbed $45^\circ$-square lattices, numerical comparisons with fully aperiodic discrete metastructures show the distinct effects of $\epsilon$ and $h$. Across the tested values, decreasing $\epsilon$ brings the discrete mean energy closer to the homogenized prediction, while increasing $h$ reduces the observed discrepancies and realization-to-realization variability. Calculations on double-cantilever beam specimens further show that increasing the perturbation amplitude stiffens the lattice, an effect captured by both the closed-form approximation for the $1$-periodic setting and the sampled homogenized response for fully aperiodic specimens.

The present framework concerns geometric perturbations of a fixed reference graph, not general random networks. Extending it to networks built from random point sets, such as Poisson point processes, would require a rule for creating edges, a treatment of random coordination and possibly disconnected or unstable clusters, and suitable conditions for a non-degenerate effective elastic response. Other extensions include random member properties, changing connectivity, and nonlinear responses. An important open problem is to establish the effective limit of fully aperiodic frame lattices under explicit stochastic and stability assumptions, and to justify the convergence of their periodized approximations as $h\to\infty$. The systematic and random errors associated with finite RVEs also warrant quantitative investigation, both analytically and numerically. Finally, higher-order extensions of the present framework may be developed to investigate size effects in disordered lattices.

\appendix

\section{Details for the zeroth-order energy}
\label{app:D0-details}

\subsection{Three-dimensional case} 
\label{app:D0-3d}

We first consider the three-dimensional case, $n=m=3$. Let $\omega\in\mathfrak{so}(3)$ with axial vector $\vartheta\in\mathbb{R}^3$, so that
\begin{equation}\label{eq:app-omega-axial-3d}
    \omega_{ij}
    =
    -e_{ijp}\vartheta_p.
\end{equation}
Rigid-rotation invariance requires
\begin{equation}\label{eq:app-superposed-rbm-3d}
    W_0(\nabla v+\omega,\theta+\vartheta)
    -
    W_0(\nabla v,\theta)
    =
    0
    \qquad
    \text{for all }
    \nabla v\in\mathbb{R}^{3\times 3},
    \quad
    \theta,\vartheta\in\mathbb{R}^3.
\end{equation}
Substituting~\eqref{eq:energy-density} into~\eqref{eq:app-superposed-rbm-3d}, grouping the terms linear in $v_{i,j}\vartheta_p$ and $\theta_p\vartheta_q$, and using~\eqref{eq:app-omega-axial-3d}, gives
\begin{equation}\label{eq:app-rbm-3d-after-substitution}
    \begin{aligned}
        \bigl(Q_{ijp}-P_{ijkl}e_{klp}\bigr)v_{i,j}\vartheta_p
        &+
        \bigl(K_{pq}-Q_{ijp}e_{ijq}\bigr)\theta_p\vartheta_q
        \\
        &+
        \frac12
        \bigl(
        P_{ijkl}e_{ijp}e_{klq}
        -2Q_{ijp}e_{ijq}
        +K_{pq}
        \bigr)\vartheta_p\vartheta_q
        =
        0.
    \end{aligned}
\end{equation}
Since this identity must hold for all $(\nabla v,\theta,\vartheta)$, the coefficients of each term vanish independently. Hence,
\begin{align}
    Q_{ijp}=P_{ijkl}e_{klp},
    \qquad
    K_{pq}=Q_{ijp}e_{ijq}.
    \label{eq:app-invariance-3d-QK}
\end{align}
Combining~\eqref{eq:app-invariance-3d-QK} further gives $K_{pq}=P_{ijkl}e_{klp}e_{ijq}$. Moreover, it follows that the coefficient of $\vartheta_p\vartheta_q$ in~\eqref{eq:app-rbm-3d-after-substitution} vanishes automatically.

We now rewrite the energy density in a more convenient form. Substituting 
$$v_{i,j}=\varepsilon_{ij}(v)+e_{jip}r_p,\qquad
\theta_i = \gamma_i + r_i, \qquad 
r_i =\frac12(\operatorname{curl}v)_i$$ into~\eqref{eq:energy-density} yields
\begin{equation}\label{eq:app-3d-cancellation}
    \begin{aligned}
        W_0(\nabla v,\theta)
        =&\;
        \frac12 P_{ijkl}\varepsilon_{ij}\varepsilon_{kl}
        +
        Q_{ijp}\gamma_p\varepsilon_{ij}
        +
        \frac12 K_{pq}\gamma_p\gamma_q
        \\
        &+
        \left(
        -Q_{ijp}e_{ijq}
        +K_{pq}
        \right)\gamma_p r_q
        +
        \left(
        -P_{ijkl}e_{klp}
        +Q_{ijp}
        \right)\varepsilon_{ij}r_p
        \\
        &+
        \frac12
        \left(
        P_{ijkl}e_{ijp}e_{klq}
        -2Q_{ijp}e_{ijq}
        +K_{pq}
        \right)r_p r_q.
    \end{aligned}
\end{equation}
Using~\eqref{eq:app-invariance-3d-QK}, all terms with $r$ vanish. Since $\varepsilon_{ij}=\varepsilon_{ji}$, only the minor-symmetric parts of $P$ and $Q$ enter this expression. We thus define
\begin{equation}\label{eq:app-CKB-from-PQK-3d}
    C_{ijkl}
    =
    \frac14
    \left(
        P_{ijkl}
        +P_{jikl}
        +P_{ijlk}
        +P_{jilk}
    \right),
    \qquad
    B_{pij}
    =
    \frac12\left(Q_{ijp}+Q_{jip}\right),
\end{equation}
and rewrite the energy density, without renaming, as
\begin{equation}
    W_0(\varepsilon,\gamma)
    =
    \frac12 C_{ijkl}\varepsilon_{ij}\varepsilon_{kl}
    +
    B_{pij}\gamma_p\varepsilon_{ij}
    +
    \frac12 K_{pq}\gamma_p\gamma_q.
\end{equation}

\subsection{Two-dimensional case}
\label{app:D0-planar}

We now specialize the preceding construction to $n=2$ and $m=1$. The rotation is a scalar, denoted by $\theta$, and Greek indices $\alpha,\beta,\mu,\nu\in\{1,2\}$ are used. The two-dimensional counterpart of~\eqref{eq:energy-density} is
\begin{equation}\label{eq:app-energy-density-2d}
    W_0(\nabla v,\theta)
    =
    \frac12 P_{\alpha\beta\mu\nu}
    v_{\alpha,\beta}v_{\mu,\nu}
    +
    Q_{\alpha\beta}\theta v_{\alpha,\beta}
    +
    \frac12 K\theta^2.
\end{equation}
Let $\omega\in\mathfrak{so}(2)$ with axial angle $\vartheta\in\mathbb{R}$, so that
\begin{equation}\label{eq:app-omega-2d}
    \omega_{\alpha\beta}
    =
    -e_{\alpha\beta}\vartheta.
\end{equation}
Rigid-motion invariance requires
\begin{equation}\label{eq:app-superposed-rbm-2d}
    W_0(\nabla v+\omega,\theta+\vartheta)
    -
    W_0(\nabla v,\theta)
    =
    0
    \qquad
    \text{for all }
    \nabla v\in\mathbb{R}^{2\times 2},
    \quad
    \theta,\vartheta\in\mathbb{R},
\end{equation}
such that
\begin{equation}\label{eq:app-rbm-2d-after-substitution}
    \begin{aligned}
        \bigl(P_{\alpha\beta 21}-P_{\alpha\beta 12}+Q_{\alpha\beta}\bigr)
        v_{\alpha,\beta}\vartheta
        &+
        \bigl(-Q_{12}+Q_{21}+K\bigr)\theta\vartheta
        \\
        &+
        \frac12
        \bigl(
        P_{1212}
        -P_{1221}
        -P_{2112}
        +P_{2121}
        -2(Q_{12}-Q_{21})
        +K
        \bigr)\vartheta^2
        =
        0.
    \end{aligned}
\end{equation}
Since this identity holds for all $(\nabla v,\theta,\vartheta)$,
\begin{align}
    Q_{\alpha\beta}
    =
    P_{\alpha\beta 12}
    -
    P_{\alpha\beta 21},\qquad
    K
    =
    Q_{12}
    -
    Q_{21}.
    \label{eq:app-invariance-2d-QK}
\end{align}
The coefficient of $\vartheta^2$ in~\eqref{eq:app-rbm-2d-after-substitution} then vanishes automatically.

Note that in the two-dimensional case, $\mathrm{D}_{vv}(k)$ contains nine quadratic coefficients, while $\mathrm{D}_{v\theta}(k)$ and $\mathrm{D}_{\theta\theta}$ contain four and one coefficients, respectively. The independent restrictions contained in~\eqref{eq:app-invariance-2d-QK} reduce these fourteen coefficients to ten independent ones. These ten coefficients are organized as six strain coefficients, three strain--relative-rotation couplings, and one relative-rotation stiffness.

We now rewrite the energy density in a more convenient form. Substituting 
$$
v_{\alpha,\beta}=\varepsilon_{\alpha\beta}(v)+e_{\beta\alpha}r,\qquad \theta
    = \gamma + r, \qquad  r = \frac12\operatorname{curl}v
$$
into~\eqref{eq:app-energy-density-2d} gives
\begin{equation}\label{eq:app-2d-cancellation}
    \begin{aligned}
        W_0(\nabla v,\theta)
        =&\;
        \frac12 P_{\alpha\beta\mu\nu}
        \varepsilon_{\alpha\beta}\varepsilon_{\mu\nu}
        +
        Q_{\alpha\beta}\gamma\varepsilon_{\alpha\beta}
        +
        \frac12 K\gamma^2
        \\
        &+
        \left(
        -Q_{12}
        +Q_{21}
        +K
        \right)\gamma r
        +
        \left(
        P_{\alpha\beta 21}
        -P_{\alpha\beta 12}
        +Q_{\alpha\beta}
        \right)\varepsilon_{\alpha\beta}r
        \\
        &+
        \frac12
        \left(
        P_{1212}
        -P_{1221}
        -P_{2112}
        +P_{2121}
        -2(Q_{12}-Q_{21})
        +K
        \right)r^2.
    \end{aligned}
\end{equation}
Using~\eqref{eq:app-invariance-2d-QK}, all terms with $r$ vanish. Since $\varepsilon_{\alpha\beta}=\varepsilon_{\beta\alpha}$, only the minor-symmetric parts of $P$ and $Q$ enter this expression. We thus define
\begin{equation}\label{eq:app-CB-from-PQK-2d}
    C_{\alpha\beta\mu\nu}
    =
    \frac14
    \left(
        P_{\alpha\beta\mu\nu}
        +P_{\beta\alpha\mu\nu}
        +P_{\alpha\beta\nu\mu}
        +P_{\beta\alpha\nu\mu}
    \right),
    \qquad
    B_{\alpha\beta}
    =
    \frac12\left(Q_{\alpha\beta}+Q_{\beta\alpha}\right).
\end{equation}
and rewrite the energy density, without renaming, as
\begin{equation}
    W_0(\varepsilon,\gamma)
    =
    \frac12 C_{\alpha\beta\mu\nu}
    \varepsilon_{\alpha\beta}\varepsilon_{\mu\nu}
    +
    B_{\alpha\beta}\gamma\varepsilon_{\alpha\beta}
    +
    \frac12 K\gamma^2.
\end{equation}
The two-dimensional energy is therefore described by six independent components of $C_{\alpha\beta\mu\nu}$, three independent components of $B_{\alpha\beta}$, and the scalar $K$.

\section{Neumann series expansion of the statistical average}
\label{app:Neumann}
Let $\delta = (\delta_{1},\dots,\delta_{p}) \in \mathbb{R}^{p}$ be a small perturbation and suppose $\mathrm{D}:\mathbb{R}^p \to \mathbb{R}^{d\times d}$ is a sufficiently differentiable, non-singular matrix-valued function admitting the Taylor series expansion
\begin{equation}
    (\mathrm{D}(\delta))_{ij} = {D}_{ij}(\delta) = {D}_{ij}(0) + A_{ijk} \delta_k + \frac{1}{2} B_{ijkl} \delta_k \delta_l + O(|\delta|^3)
\label{eq:Dexp}
\end{equation}
about $\delta = 0$ (summation convention implied), where
\begin{equation}
A_{ijk} = \frac{\partial {D}_{ij}}{\partial \delta_k}(0), \quad
B_{ijkl} = \frac{\partial^2 {D}_{ij}}{\partial \delta_k \partial \delta_l}(0).
\label{eq:derivatives}
\end{equation}
Factoring out $\mathrm{D}(0)$ and letting $\mathrm{I}$ denote the identity matrix, we further write
\begin{equation}
    {D}_{ij}(\delta) = {D}_{im}(0) \left( \mathrm{I}_{mj} + {D}^{-1}_{mn}(0) \left( A_{njk} \delta_k + \frac{1}{2} B_{njkl} \delta_k \delta_l + O(|\delta|^3) \right) \right).
\label{eq:DexpFact}
\end{equation}

Recall the Neumann expansion
\begin{equation}
    (\mathrm{I} + \mathrm{M})^{-1} = \sum_{s=0}^{\infty} (-1)^s \mathrm{M}^s
    \label{eq:neumann}
\end{equation}
for a matrix $\mathrm{M}$ with $\|\mathrm{M}\|_\infty<1$. Assuming that the dominant term in the series~\eqref{eq:Dexp} is $\mathrm{D}(0)$ and that $\delta$ is small, we set
\begin{equation}
M_{ij} \coloneqq {D}^{-1}_{im}(0) \left( A_{mjk} \delta_k + \frac{1}{2} B_{mjkl} \delta_k \delta_l + O(|\delta|^3) \right).
\label{eq:M}
\end{equation}
Replacing this expression in~\eqref{eq:neumann} and using~\eqref{eq:DexpFact} readily gives
\begin{equation}
    {D}^{-1}_{ij}(\delta) = \left( \mathrm{I}_{im} + M_{im} \right)^{-1} {D}^{-1}_{mj}(0) = \sum_{s=0}^{\infty} (-1)^s (\mathrm{M}^s)_{im} \,{D}^{-1}_{mj}(0).
    \label{eq:invD}
\end{equation}
Note that
\begin{equation}
(\mathrm{M}^2)_{ij} = {D}_{im}^{-1}(0) \left[A_{mnp} {D}_{nq}^{-1}(0) A_{qjl}  \delta_p \delta_l\right] + O(|\delta|^3).
\end{equation}
Then, truncating the series at $s=2$, we have
\begin{equation}
\begin{aligned}
    {D}^{-1}_{ij}(\delta) \approx {D}^{-1}_{ij}(0) - {D}^{-1}_{im}(0) A_{mlk} {D}^{-1}_{lj}(0) \delta_k   - \frac{1}{2} {D}^{-1}_{im}(0) B_{mlkn} {D}^{-1}_{lj}(0) \delta_k \delta_n  \\
     + \, {D}_{im}^{-1}(0) \left[A_{mnp} {D}_{nq}^{-1}(0) A_{qlr}  \delta_p \delta_r\right] {D}^{-1}_{lj}(0) + O(|\delta|^3).
\label{eq:Neumann_invD_delta}
\end{aligned}
\end{equation}

Let us now suppose that the variables $\delta_i$ follow a normal distribution $\mathcal{N}(0,\sigma^2)$, such that $\langle \delta_i \rangle = 0$ and $\langle \delta_i \delta_j \rangle = \sigma^2 I_{ij}$, with $I_{ij}$ representing the Kronecker delta. Noting that the odd moments are zero, the statistical average of the inverse matrix~\eqref{eq:invD} then follows as
\begin{equation}
\begin{aligned}
\langle {\rm D}^{-1}(\delta) \rangle_{ij} &= {D}^{-1}_{ij}(0) - \frac{1}{2} \sigma^2 {D}^{-1}_{im}(0) B_{mlkk} {D}^{-1}_{lj}(0) \\
&\quad + \sigma^2 {D}^{-1}_{im}(0) A_{mnp} {D}^{-1}_{nq}(0) A_{qlp} {D}^{-1}_{lj}(0) + O(\sigma^4).
\end{aligned}
\end{equation}
Applying the Neumann expansion once more to the averaged inverse gives
\begin{equation}
\begin{aligned}
{D}_{ij}(\sigma)
&=
\langle \mathrm{D}^{-1}(\delta) \rangle^{-1}_{ij}  = {D}_{ij}(0) + \frac{1}{2} \sigma^2 B_{ijkk}
- \sigma^2 A_{inr} {D}^{-1}_{nq}(0) A_{qjr} + O(\sigma^4).
\end{aligned}
\label{eq:neumann_averaging}
\end{equation}
On the other hand, directly averaging~\eqref{eq:Dexp} gives
\begin{equation}
\bar{D}_{ij}(\sigma)
=
\left\langle \mathrm D(\delta)\right\rangle_{ij}
=
D_{ij}(0)
+
\frac{1}{2}\sigma^2B_{ijkk}
+
O(\sigma^4).
\label{eq:taylor-coefficient-average}
\end{equation}
Thus, $\mathrm{D}(\sigma)$ and $\bar{\mathrm D}(\sigma)$ generally differ at order $\sigma^2$. The approximation $\mathrm D(\sigma)\approx\bar{\mathrm D}(\sigma)$ used in~\eqref{eq:neumann_averaging_2} is obtained by neglecting the quadratic term involving the first derivatives $A_{ijk}$. The expansion is local in perturbation amplitude and presumes smoothness, invertibility, and control of the remainder in the neighborhood being sampled; for an unbounded Gaussian law it is an asymptotic approximation rather than a uniform guarantee over all realizations.

\bibliography{biblio}

\begin{thebibliography}{35}
\providecommand{\natexlab}[1]{#1}
\providecommand{\url}[1]{\texttt{#1}}
\expandafter\ifx\csname urlstyle\endcsname\relax
  \providecommand{\doi}[1]{doi: #1}\else
  \providecommand{\doi}{doi: \begingroup \urlstyle{rm}\Url}\fi

\bibitem[Gibson and Ashby(1999)]{Gibson1999}
L.J. Gibson and M.F. Ashby.
\newblock \emph{{Cellular solids: structure and properties}}.
\newblock Cambridge University Press, Cambridge, 1999.

\bibitem[Ashby(2006)]{Ashby2006}
M.F. Ashby.
\newblock {The properties of foams and lattices}.
\newblock \emph{Philosophical Transactions of the Royal Society A:
  Mathematical, Physical and Engineering Sciences}, 364\penalty0
  (1838):\penalty0 15--30, 2006.

\bibitem[Fleck et~al.(2010)Fleck, Deshpande, and Ashby]{Fleck2010}
N.A. Fleck, V.S. Deshpande, and M.F. Ashby.
\newblock {Micro-architectured materials: past, present and future}.
\newblock \emph{Proceedings of the Royal Society A: Mathematical, Physical and
  Engineering Sciences}, 466\penalty0 (2121):\penalty0 2495--2516, 2010.

\bibitem[Bertoldi et~al.(2017)Bertoldi, Vitelli, Christensen, and van
  Hecke]{Bertoldi2017}
K.~Bertoldi, V.~Vitelli, J.~Christensen, and M.~van Hecke.
\newblock {Flexible mechanical metamaterials}.
\newblock \emph{Nature Reviews Materials}, 2\penalty0 (11):\penalty0 17066,
  2017.

\bibitem[Jiao et~al.(2023)Jiao, Mueller, Raney, Zheng, and Alavi]{Jiao2023}
P.~Jiao, J.~Mueller, J.R. Raney, X.~Zheng, and A.H. Alavi.
\newblock {Mechanical metamaterials and beyond}.
\newblock \emph{Nature Communications}, 14\penalty0 (1):\penalty0 6004, 2023.

\bibitem[Romijn and Fleck(2007)]{romijn2007fracture}
N.E.R. Romijn and N.A. Fleck.
\newblock The fracture toughness of planar lattices: Imperfection sensitivity.
\newblock \emph{Journal of the Mechanics and Physics of Solids}, 55:\penalty0
  2538--2564, 2007.

\bibitem[Fulco et~al.(2025)Fulco, Budzik, Xiao, Durian, and Turner]{Fulco2025}
S.~Fulco, M.K. Budzik, H.~Xiao, D.J. Durian, and K.T. Turner.
\newblock {Disorder enhances the fracture toughness of 2D mechanical
  metamaterials}.
\newblock \emph{PNAS {Nexus}}, 4\penalty0 (2):\penalty0 pgaf023, 2025.

\bibitem[Choukir et~al.(2025)Choukir, Manohara, and Singh]{Choukir2025}
S.~Choukir, N.~Manohara, and C.V. Singh.
\newblock Disorder unlocks the strength-toughness trade-off in metamaterials.
\newblock \emph{Applied Materials Today}, 42:\penalty0 102579, 2025.

\bibitem[Mukhopadhyay and Adhikari(2017)]{mukhopadhyay2017stochastic}
T.~Mukhopadhyay and S.~Adhikari.
\newblock Stochastic mechanics of metamaterials.
\newblock \emph{Composite Structures}, 162:\penalty0 85--97, 2017.

\bibitem[Zaiser and Zapperi(2023)]{zaiser2023disordered}
M.~Zaiser and S.~Zapperi.
\newblock Disordered mechanical metamaterials.
\newblock \emph{Nature Reviews Physics}, 5\penalty0 (11):\penalty0 679--688,
  2023.

\bibitem[Deshpande et~al.(2001{\natexlab{a}})Deshpande, Fleck, and
  Ashby]{Deshpande2001octet}
V.S. Deshpande, N.A. Fleck, and M.F. Ashby.
\newblock {Effective properties of the octet-truss lattice material}.
\newblock \emph{Journal of the Mechanics and Physics of Solids}, 49\penalty0
  (8):\penalty0 1747--1769, 2001{\natexlab{a}}.

\bibitem[Deshpande et~al.(2001{\natexlab{b}})Deshpande, Ashby, and
  Fleck]{Deshpande2001}
V.S. Deshpande, M.F. Ashby, and N.A. Fleck.
\newblock {Foam topology: bending versus stretching dominated architectures}.
\newblock \emph{Acta Materialia}, 49:\penalty0 1035--1040, 2001{\natexlab{b}}.

\bibitem[Vigliotti and Pasini(2012)]{Vigliotti2012}
A.~Vigliotti and D.~Pasini.
\newblock {Stiffness and strength of tridimensional periodic lattices}.
\newblock \emph{Computer Methods in Applied Mechanics and Engineering},
  229-232:\penalty0 27--43, 2012.

\bibitem[Phlipot and Kochmann(2019)]{Phlipot2019}
G.P. Phlipot and D.M. Kochmann.
\newblock {A quasicontinuum theory for the nonlinear mechanical response of
  general periodic truss lattices}.
\newblock \emph{Journal of the Mechanics and Physics of Solids}, 124:\penalty0
  758--780, 2019.

\bibitem[Danesh et~al.(2023)Danesh, Brepols, and Reese]{Danesh2023}
H.~Danesh, T.~Brepols, and S.~Reese.
\newblock {Challenges in two-scale computational homogenization of mechanical
  metamaterials}.
\newblock \emph{PAMM}, 23\penalty0 (1):\penalty0 e202200139, 2023.

\bibitem[Weinberg(2023)]{Weinberg2023}
K.~Weinberg.
\newblock {Data-driven finite element computation of microstructured
  materials}.
\newblock \emph{PAMM}, 23\penalty0 (4):\penalty0 e202300285, 2023.

\bibitem[Zhang and Bhattacharya(2024)]{Zhang2024}
Y.~Zhang and K.~Bhattacharya.
\newblock {Iterated learning and multiscale modeling of history-dependent
  architectured metamaterials}.
\newblock \emph{Mechanics of Materials}, 197:\penalty0 105090, 2024.

\bibitem[Zhou et~al.(2026)Zhou, Ulloa, Ravichandran, and Andrade]{Zhou2026}
Z.~Zhou, J.~Ulloa, G.~Ravichandran, and J.E. Andrade.
\newblock {Tensegrity structures and data-driven analysis for 3D cell
  mechanics}.
\newblock \emph{Computer Methods in Applied Mechanics and Engineering},
  448:\penalty0 118406, 2026.

\bibitem[Braides and Gelli(2004)]{Braides2004}
A.~Braides and M.S. Gelli.
\newblock {The passage from discrete to continuous variational problems: a
  nonlinear homogenization process}.
\newblock In P.~Ponte~Casta{\~n}eda, J.J. Telega, and B.~Gambin, editors,
  \emph{Nonlinear Homogenization and Its Applications to Composites,
  Polycrystals and Smart Materials}, volume 170 of \emph{NATO Science Series
  II: Mathematics, Physics and Chemistry}, pages 45--63. Kluwer Academic
  Publishers, Dordrecht, 2004.

\bibitem[Ariza et~al.(2024)Ariza, Conti, and Ortiz]{Ariza2024}
M.P. Ariza, S.~Conti, and M.~Ortiz.
\newblock {Homogenization and continuum limit of mechanical metamaterials}.
\newblock \emph{Mechanics of Materials}, 196:\penalty0 105073, 2024.

\bibitem[Eringen(1966)]{Eringen1966}
A.C. Eringen.
\newblock {Linear theory of micropolar elasticity}.
\newblock \emph{Journal of Mathematics and Mechanics}, 15\penalty0
  (6):\penalty0 909--923, 1966.

\bibitem[Ulloa et~al.(2025)Ulloa, Ariza, Andrade, and Ortiz]{Ulloa2025}
J.~Ulloa, M.P. Ariza, J.E. Andrade, and M.~Ortiz.
\newblock Homogenized models of mechanical metamaterials.
\newblock \emph{Computer Methods in Applied Mechanics and Engineering},
  433:\penalty0 117454, 2025.

\bibitem[Ulloa et~al.(2024)Ulloa, Ariza, Andrade, and Ortiz]{Ulloa2024}
J.~Ulloa, M.P. Ariza, J.E. Andrade, and M.~Ortiz.
\newblock {Fracture and size effect in mechanical metamaterials}.
\newblock \emph{Journal of the Mechanics and Physics of Solids}, 193:\penalty0
  105860, 2024.

\bibitem[Rayneau-Kirkhope et~al.(2019)Rayneau-Kirkhope, Bonfanti, and
  Zapperi]{RayneauKirkhope2019}
D.~Rayneau-Kirkhope, S.~Bonfanti, and S.~Zapperi.
\newblock {Density scaling in the mechanics of a disordered mechanical
  meta-material}.
\newblock \emph{Applied Physics Letters}, 114\penalty0 (11):\penalty0 111902,
  2019.

\bibitem[Dal~Maso and Modica(1986)]{DalMaso1986}
G.~Dal~Maso and L.~Modica.
\newblock Nonlinear stochastic homogenization.
\newblock \emph{Annali di Matematica Pura ed Applicata}, 144:\penalty0
  347--389, 1986.

\bibitem[Alicandro et~al.(2011)Alicandro, Cicalese, and Gloria]{Alicandro2011}
R.~Alicandro, M.~Cicalese, and A.~Gloria.
\newblock Integral representation results for energies defined on stochastic
  lattices and application to nonlinear elasticity.
\newblock \emph{Archive for Rational Mechanics and Analysis}, 200\penalty0
  (3):\penalty0 881--943, 2011.

\bibitem[Milton(2002)]{Milton2002}
G.W. Milton.
\newblock \emph{The Theory of Composites}, volume~6 of \emph{Cambridge
  Monographs on Applied and Computational Mathematics}.
\newblock Cambridge University Press, Cambridge, 2002.

\bibitem[Torquato(2002)]{Torquato2002}
S.~Torquato.
\newblock \emph{Random Heterogeneous Materials: Microstructure and Macroscopic
  Properties}, volume~16 of \emph{Interdisciplinary Applied Mathematics}.
\newblock Springer, New York, 2002.

\bibitem[Kanit et~al.(2003)Kanit, Forest, Galliet, Mounoury, and
  Jeulin]{Kanit2003}
T.~Kanit, S.~Forest, I.~Galliet, V.~Mounoury, and D.~Jeulin.
\newblock Determination of the size of the representative volume element for
  random composites: statistical and numerical approach.
\newblock \emph{International Journal of Solids and Structures}, 40\penalty0
  (13--14):\penalty0 3647--3679, 2003.

\bibitem[Bourgeat and Piatnitski(2004)]{Bourgeat2004}
A.~Bourgeat and A.~Piatnitski.
\newblock Approximations of effective coefficients in stochastic
  homogenization.
\newblock \emph{Annales de l'Institut Henri Poincar{\'e} (B) Probability and
  Statistics}, 40\penalty0 (2):\penalty0 153--165, 2004.

\bibitem[Gloria et~al.(2015)Gloria, Neukamm, and
  Otto]{gloria2015quantification}
A.~Gloria, S.~Neukamm, and F.~Otto.
\newblock Quantification of ergodicity in stochastic homogenization: optimal
  bounds via spectral gap on {Glauber} dynamics.
\newblock \emph{Inventiones Mathematicae}, 199\penalty0 (2):\penalty0 455--515,
  2015.

\bibitem[Haberland et~al.(2024)Haberland, Jaap, Neukamm, Sander, and
  Varga]{Haberland2024}
S.~Haberland, P.~Jaap, S.~Neukamm, O.~Sander, and M.~Varga.
\newblock Representative volume element approximations in elastoplastic spring
  networks.
\newblock \emph{Multiscale Modeling \& Simulation}, 22\penalty0 (1):\penalty0
  588--638, 2024.

\bibitem[Timoshenko and Young(1965)]{TimoshenkoYoung1965}
S.P. Timoshenko and D.H. Young.
\newblock \emph{{Theory of structures}}.
\newblock McGraw-Hill, New York, 2nd edition, 1965.

\bibitem[Maso(1993)]{Dalmaso1993}
G.~Dal Maso.
\newblock \emph{{An introduction to {$\Gamma$}-convergence}}.
\newblock Progress in Nonlinear Differential Equations and their Applications,
  8. Birkh\"auser Boston Inc., Boston, MA, 1993.

\bibitem[Rockafellar(1970)]{Rockafellar1970}
R.T. Rockafellar.
\newblock \emph{Convex analysis}.
\newblock Princeton University Press, 1970.

\end{thebibliography}

\end{document}